\documentclass{amsart}
\usepackage{a4wide,tikz,enumerate,stmaryrd,hyperref}

\title{Higher-dimensional distance theorems and Brun algorithm}

\author[P.~Arnoux]{Pierre Arnoux}
\address{Institut de Mathématiques de Marseille, Aix-Marseille Université, Campus de Luminy,  F-13288 Marseille, France}
\email{pierre@pierrearnoux.fr}
\author[V.~Berthé]{Valérie Berthé}
\address{Université Paris Cité, CNRS, IRIF, F-75013 Paris, France}
\email{berthe@irif.fr, steiner@irif.fr}
\author[D.~H.~Kim]{Dong Han Kim}
\address{Department of Mathematics Education, Dongguk University, Seoul, 04620 Korea}
\email{kim2010@dgu.ac.kr}
\author[W.~Steiner]{Wolfgang Steiner}
\author[J. M. Thuswaldner]{Jörg M. Thuswaldner}
\address{Chair of Mathematics and Statistics, University of Leoben, A-8700 Leoben, Austria}
\email{joerg.thuswaldner@unileoben.ac.at}

\newtheorem{lemma}{Lemma}[section]
\newtheorem{theorem}[lemma]{Theorem}
\newtheorem{proposition}[lemma]{Proposition}
\theoremstyle{remark}
\newtheorem{remark}[lemma]{Remark}
\newtheorem{example}[lemma]{Example}

\numberwithin{equation}{section}

\newcommand{\transp}[1]{{\vphantom{#1}}^\textup{t} #1}

\newcommand{\bfe}{\mathbf{e}}
\newcommand{\bfl}{\boldsymbol{\ell}}
\newcommand{\bfn}{\mathbf{n}}
\newcommand{\bfu}{\mathbf{u}}
\newcommand{\bfv}{\mathbf{v}}

\newcommand{\bfx}{\mathbf{x}}
\newcommand{\bfy}{\mathbf{y}}

\newcommand{\bfM}{\mathbf{M}}
\newcommand{\bfS}{\mathbf{S}}
\newcommand{\bbN}{\mathbb{N}}

\newcommand{\bbR}{\mathbb{R}}
\newcommand{\bbT}{\mathbb{T}}
\newcommand{\bbZ}{\mathbb{Z}}

\newcommand{\bfalpha}{{\boldsymbol{\alpha}}}
\newcommand{\bfsigma}{{\boldsymbol{\sigma}}}

\newcommand{\calA}{\mathcal{A}}
\newcommand{\calR}{\mathcal{R}}
\newcommand{\calS}{\mathcal{S}}
\newcommand{\calT}{\mathcal{T}}

\newcommand{\myvcenter}[1]{\ensuremath{\vcenter{\hbox{#1}}}}

\newcommand{\EOS}{E_1^*}
\newcommand{\EOSS}{E_1^*(\sigma)}

\newcommand{\sBrun}{\beta}
\newcommand{\tBrun}{\transp{\!\beta}}

\date{\today}

\begin{document} 
\maketitle

\dedicatory{\begin{center}\emph{This paper is dedicated to the memory of Vera Turán Sós, \\ whose mathematical insight and  encouragement continue to inspire us.}\end{center}}

\begin{abstract}
For a given real number $\alpha$, let us place  the points $0, \alpha, 2\alpha, \dots, N\alpha$ on the unit circle. 
These points partition the unit circle into intervals having at most three lengths, one being the sum of the other two; this is the three distance theorem that was first proved in 1958 by V.~T.~S\'os.
There are even only two lengths for infinitely many integers $N$ related to the continued fraction expansion of $\alpha$.
We consider two dual higher-dimensional versions of this latter statement. Both of them are obtained by the Brun multidimensional continued fraction algorithm upon which  we superimpose a combinatorial structure, expressed in terms of substitutions and symbolic dynamics.
For the first two-dimensional version, we place points $n_1\alpha_1 + n_2 \alpha_2$ on the unit circle, for $(n_1,n_2)$ contained in a finite subset of $\mathbb{Z}^2$.
We consider sets where the number of lengths is very small, namely 3, at the cost that the sets are no more squares or rectangles (but contain arbitrarily large squares when the size of the sets increases).
We also consider the dual case of translations on the two-dimensional torus and provide, for each $N$, Kronecker tessellations with 6 pieces translated by vectors $\mathbf{0}, \bfalpha, \dots, N\bfalpha$.
We also extend these constructions to higher dimensions. 
The involved sets and pieces are generated by symbolic and geometric versions of the Brun algorithm. 
\end{abstract}

\section{Introduction}
Let us fix an irrational number~$\alpha$.  The fractional parts of the points $0, \alpha, 2\alpha, \dots, N\alpha$ partition the unit circle into intervals having at most three lengths, one being the sum of the other two.  This is the \emph{three distance theorem} (also called the three length, the three gap, or else, the three step theorem). 
It was initially conjectured by Steinhaus, first proved by V.~T.~S\'os \cite{Sos:1958}  (see also  \cite{Sos:57}) and  independently by Sur\'anyi \cite{Suranyi:1958}, and then by Slater \cite{Slater:1964}, \'Swierczkowski \cite{Swier:59}, and Halton \cite{Halton:1965}.  Numerous proofs now  exist,  combinatorial  \cite{Liang:1979} as well  as dynamical \cite{Marklov17}.  Moreover, there exist infinitely many positive integers~$N$ for which  there are  exactly two lengths. The lengths are provided by the continued fraction expansion of~$\alpha$, and the integers corresponding to the two length case are provided by the intermediate convergents (corresponding to good approximations and not  only  to best approximations  of $\alpha)$. In the present paper, we consider analogs of this two distance theorem in higher dimension.

As recalled by V.~T.~S\'os in the interview \cite{Sos:Simon}, Steinhaus mentioned in September 1956    the three length theorem as a  conjecture to  V.~T.~S\'os, which she then proved. She explained in this same interview: ``I became so much interested in it that I realized that this so-called three distance theorem gives a possibility  to give in some sense a new way how to start in  Diophantine approximation, how to define continued fractions.''  This became apparent very early in her works on discrepancy \cite{Sos:57}  in relation with Ostrowski expansions, or on one-dimensional inhomogeneous Diophantine approximation \cite{Sos:58bis}. However, as stressed by V.~T.~S\'os, the three distance theorem goes well beyond Diophantine approximation: ``It is very much related to dynamical systems and to ergodic theory. [\dots] Quite a lot of properties  hold for the orbits of a point in an ergodic transformation. [\dots] In dynamical systems, the Diophantine approximation of the fractional part of the $n \alpha$ sequence plays a very important role.'' As illustration, see \cite{HM:17,HR:22}  with a dynamical view, or else \cite{CT:24} with a  measure-theoretic approach,
which develop connections  between multi-dimensional distance theorems and the Littlewood conjecture.

The three distance theorem is surprising at first glance, especially when considering the property of uniform distribution for a Kronecker sequence $(n \alpha)_n$, with $\alpha$ being irrational. This global randomness contrasts sharply with the highly structured local behavior of the gap distribution provided by the three  distance  theorem  (as highlighted, for example, in \cite{BGS:2017}).
And in fact, examining fine-scale statistics such as the behavior of gaps between successive values modulo~1 of a sequence provides a more nuanced measure of randomness than equidistribution alone. We recall that the gap distribution (i.e., the nearest-neighbor spacing) of a sequence of independent and identically uniformly distributed random variables is Poissonian. Notably, this is conjectured to hold for the sequence $n^d \alpha$ for $d\geq 2$ for a.e.~$\alpha$ \cite{RudnickSarnakZaharescu2001}. 
 
A~striking fact concerning the three distance theorem  and its generalizations is that they lie at the intersection of various fields of mathematics, involving a large set of viewpoints, running from  dynamical systems to quantum chaos.
Of course, dynamical systems play a key role here with the  translation by a real number~$\alpha$  modulo~1, or by a vector~$\bfalpha$, leading to higher dimension generalizations with translations acting on tori, involving also adelic versions, as considered in \cite{DH:23}. The words coding the successive lengths play a prominent role in word combinatorics, as considered e.g.\ in  \cite{Ravenstein:1988,Siegel:2001,BR:2024}; see moreover  \cite{Taha}, where the lengths generated by  exchanges of three intervals  are related to zippered rectangle decompositions of tori.
Additive combinatorics  come  into play as well, as developed e.g.\ in \cite{BGS:2017}, where it is proved that, for any subset~$A$ of the set of points $\{ n \alpha : 1 \leq n \leq N\} $ in $\bbR/ \bbZ$, the number of distinct   distances given by the set  $A$ is at most $2\sqrt{ 2} N {+} 1$.    V.~T.~S\'os \cite{FriedSos:1992} has in particular  developed generalizations of her result for groups; see also \cite{BringerSchmidt:2008} for generalizations stated in terms of isometries of compact Riemannian manifolds and the distribution of points along their geodesics \cite{DHW:2022,MP:2020}, or else \cite{bocktingconrad2020sospermutations,nagata2024congruentialrecurrencecharacterizesinverses} in relation with so-called S\'os permutations. The present work which  relates  symbolic dynamical systems,   multidimensional continued fractions and fractal geometry is an  illustration of  the  many  fields involved in the study of  generalizations of distance theorems.  

\smallskip
There are two natural types of generalizations in the higher dimensional setting, corresponding to two dual Diophantine frameworks for vectors $\bfalpha \in \bbR^d$: 
The first gives distance theorems for the values of scalar products $\langle \bfn, \bfalpha\rangle$ modulo~$\mathbb{Z}$, with $\bfn \in \bbZ^d$, the second for points of the form~$n\bfalpha$ modulo~$\bbZ^d$. From a Diophantine viewpoint, the  first framework  corresponds to minimization of linear forms in $d$~variables defined on the one-dimensional torus~$\bbT$,  and the second framework to simultaneous approximation in the $d$-dimensional torus $\bbR^d/\bbZ ^d$. Dynamically, one considers $\bbZ^d$-actions by translations on the one-dimensional torus $\bbT = \mathbb{R}/\mathbb{Z}$ in the first setting, and orbits under toral translations acting on the $d$-dimensional torus~$\bbT^d$ in the second setting. We study both types of higher dimensional generalizations in this paper.

We first consider points $n_1\alpha_1+n_2\alpha_2 \in \bbT$, $(n_1,n_2) \in \calS$, for some finite set $\calS \subset \bbZ^2$. 
M.~Boshernitzan in his correspondence with F.~J.~Dyson from 1991 and~1992 (quoted in \cite{Bleher:12}) seems to be the first to consider general convex domains of points 
for such sets~$\calS$ (instead of squares or rectangles) in this setting; see also \cite{Bleher:12,HM:17}. 
The general situation for squares and rectangles was considered by Erd\H{o}s (as recalled in \cite{GeelenSimpson}), and also in \cite{Liang:1979,ChungGraham,GeelenSimpson,FH:95,Chevallier,Bleher:12,HM:17}.
For squares, it is proved in \cite{HM:17} that the number of lengths is generically unbounded, with an approach via homogeneous dynamics based on the ergodic properties of the diagonal action on the space of lattices.
However, there are natural cases where the number of distances does not depend on the size of the squares.
For instance, for each badly approximable vector $(\alpha_1,\alpha_2)$, the number of distances is bounded by a constant $K(\alpha_1,\alpha_2)$, by Boshernitzan and Dyson; for a proof, see \cite{Bleher:12}.
By \cite{haynes2026}, linear forms with cubic algebraic coefficients can produce arbitrarily many distinct gap lengths when considering rectangles with varying shape, in contrast to a result from the  above-mentioned correspondence between Boshernitzan and Dyson which shows that enlarging a rectangle while preserving its proportions cannot make the number of distinct gap lengths unbounded.
The badly approximable condition is not necessary: in \cite{BerKim:18}, examples of pairs of real numbers $(\alpha_1,\alpha_2)$, with $1,\alpha_1, \alpha_2$ rationally independent are provided for which there are at most seven lengths  for every square, with $(\alpha_1,\alpha_2)$ not badly approximable.
The proof avoids the use of a higher-dimensional analogue of continued fractions, and relies  on delicate  shufflings of  the  (regular) continued fraction expansions of $\alpha_1$ and~$\alpha_2$ with  partial quotients that tend quickly to infinity.

Although our result will be less strong for $d\ge 3$ than for $d=2$, we provide it for arbitrary dimensions~$d$. Our aim is to maintain a bounded number of distances when considering  points $n_1\alpha_1+ \cdots + n_d\alpha_d$, $(n_1,\ldots, n_d) \in \calS_m$, for a family of finite sets $(\calS_m)_m$ with $\calS_m \subset \bbZ^d$ for all~$m$. In particular, we want to get the number of distances as small as possible. It turns out that we can manage to get down to $d{+}1$ distances, at the cost that the sets are no more squares or rectangles, and not even convex in general. Indeed, we provide a family of \emph{connected sets} (the meaning of connectedness will be made precise later), for which there are only $d{+}1$~lengths, with the cardinality of points in~$\calS_m$ tending to infinity and $\calS_m$ containing arbitrarily large squares. Here again, continued fractions play a crucial role. The sets~$\calS_m$ are generated by symbolic and geometric versions of the Brun multidimensional continued fraction algorithm. 
Such a multidimensional algorithm associates a sequence of square matrices of size~$d{+}1$ with non-negative  integer entries to any fixed vector $\bfalpha \in (0,1)^d$.
We then  superimpose a combinatorial structure upon these  generated sequences of matrices.
One assigns to each square matrix~$M$ that can be produced by the Brun algorithm a \emph{substitution}~$\sigma$ on a $d{+}1$~letter alphabet, i.e., a combinatorial rule that replaces letters by words, in a way that the matrix~$M$ counts the number of occurrences of letters in the images of each letter under the substitution~$\sigma$; see Section~\ref{sec:background}.
Substitutions generate infinite words and can be considered as one-dimensional objects. We then use the formalism developed in  \cite{Arnoux-Ito:01} that allows the generation of $d{+}1$-dimensional objects based on duality. These are the higher-dimensional dual geometric substitutions that will generate the sets~$\calS_m$. 
A~striking fact is that the resulting sets obtained by iterating these dual substitutions are based on approximations of \emph{discrete  planes} \cite{Arnoux-Ito:01,Fer09}.
By discrete plane, we mean a discretized version of a Euclidean plane; see Section~\ref{sec:background} for corresponding definitions.
The main difficulty is then to prove that the set~$\calS_m$ contains a ball of radius~$r_m$ tending to infinity with~$m$, which we prove when $d=2$ 
by relying on  results from \cite{BBJS14}.
The corresponding result is stated as follows and proved in Section~\ref{sec:LFproofs}.  A vector  $\bfalpha= (\alpha_1, \dots, \alpha_d)  \in \bbR^d$ is said to 
be \emph{totally irrational}  if $1, \alpha_1, \cdots, \alpha_d$ are rationally independent.

\begin{theorem} \label{t:SN}
For each totally irrational vector $\bfalpha \in \bbR^d$, the Brun algorithm provides an increasing family of $2$-connected subsets $(\calS_m)_{m\ge0}$ of $\bbZ^d$ such that the set $\{\langle \bfalpha, \bfx \rangle : \bfx \in \calS_m\}$ partitions the torus $\bbR/\bbZ$ into intervals having $d{+}1$ lengths.
When $d=2$, the sets~$\calS_m$ contain arbitrarily large balls  when $m$ tends to infinity. 
\end{theorem}

For $d=1$, the sets~$\calS_m$ are described in Section~\ref{subsec:ex:CF} in relation with intermediate convergents and Farey approximations.
For $d \le 9$, we conjecture that the sets~$\calS_m$ contain arbitrarily large balls for almost all $\bfalpha \in \bbR^d$.
The upper bound~9 is related to strong convergence properties of the Brun algorithm that we discuss below, supported by numerical experiments from \cite{BST21}.

We consider  now the case of rotations on the torus~$\bbT^d$, i.e., Kronecker sequences $(n\bfalpha)_{n\ge0}$ viewed  modulo~$\mathbb{Z}^d$, for a $d$-dimensional real vector~$\bfalpha$. There are two types of ``distances'' to look at, namely neighbouring distances (and even directional nearest neighbours), and  ``triangulations'' (based e.g.\ on Voronoi diagrams, as in \cite{Chevallier:97}) of~$\bbR^d$ with set of vertices $\{n \bfalpha : 0\leq n < N\} {+} \bbZ^d$, or equivalently, tilings of~$\bbT^d$ with sets of control points $\{n \bfalpha :  0\leq n < N\}$. We call them \emph{Kronecker tessellations}.
Recently, neighbouring distances attracted a lot of attention, and upper bounds for the number of nearest neighbor distances have been established for various norms \cite{Chevallier:96,Vijay:2008,Shulga,HR:21,MM:26}.
As highlighted in \cite{Marklov17,HM:17}, neighbouring distances can be expressed in terms of functions on the space $\mathrm{SL}(d{+}1,\bbZ) \backslash \mathrm{SL}(d{+}1,\bbR)$ of unimodular lattices in~$\bbR^{d+1}$.
For the Euclidean norm, upper bounds on the number of distances can also expressed in terms of kissing numbers (the maximum number of equal radius balls that can touch a single ball in dimension~$d$), as stressed in \cite{HM:2022}, where it is shown that in two dimensions at most 5 distinct distances appear for nearest neighbors and that this bound is sharp. In three dimensions, there are at most 9 distinct distances by a recent preprint of Shulga~\cite{Shulga}, who also makes the connection with best simultaneous approximation, inspired by \cite{Chevallier:96}. Numerical experiments are made in \cite{Dettmann}; see also the constructions by Weiß \cite{Weiss}  in dimension $d \in \{2,3\}$ with very low number of different nearest neighbor distances. 

In this paper, we focus on Kronecker triangulations, inspired by \cite{Chevallier:2014} (see also \cite{Chevallier:96bis}), where a triangulation of~$\bbR^2$ invariant under $\bbZ^2$-translations is provided, having at most 10 different triangles, set of vertices $\{0, \bfalpha, \dots, (N{-}1) \bfalpha\} + \bbZ^2$, and maximum of the diameters tending to~0 with~$N$. In \cite{Chevallier:97}, convex polytopes are considered in arbitrary dimension.
Again relying on Brun's algorithm, we provide tessellations (or tilings) of~$\bbT^2$ (respectively~$\bbT^3$) with~6 (respectively~8) pieces.

\begin{theorem}\label{theo:triangulation}
Let $d \in \{2,3\}$. For almost every $\bfalpha \in \bbR^d$, and for every $N\geq 1$, we can construct a Kronecker tessellation $\bbT^d = \bigcup_{0\le n< N} \big(n\bfalpha + \calT_N(n)\big)$ with at most $2d{+}2$ different pieces~$\calT_N(n)$, $0 \le n < N$. 
Moreover, the diameter of these pieces tends to~$0$ with~$N$, and the pieces are the closure of their interior.
\end{theorem}

This theorem is  proved in Section~\ref{sec:dual}. Its proof relies on \emph{strong convergence} properties of the Brun algorithm, more precisely that the (column) vectors of the matrices $M_0\cdots M_m$ produced by this  multidimensional continued fraction algorithm are arbitrarily close to the line that is approximated. A~way to measure the ``strongness'' of convergence of a multidimensional continued fraction algorithm is provided by its (first and second) Lyapunov exponents; see \cite{Lagarias:93}.  We need here the second Lyapunov exponent to be negative for having (generically) strong convergence, which is proved only for $d=2$ (see \cite{FUKE96,Meester,Schratzberger:98,Broise}) and $d=3$ (see \cite{Schratzberger:01}).  Note that numerical experiments from \cite{BST21} indicate that the Brun algorithm ceases to be strongly convergent in dimension larger than or equal to~$10$.

The pieces~$\calT_N(n)$ given in this theorem have fractal boundary. 
It is natural to ask whether Chevallier's bound of 10 triangles (for $d=2$) can be improved if we only require pieces with smooth boundary. 

\smallskip
The outline of this paper is as follows. The required background is recalled in Section~\ref{sec:background}. In Section~\ref{sec:choice}, we recall how to associate substitutions with the Brun algorithm.
Section~\ref{sec:LFproofs} is devoted to the case of  distances generated by Kronecker linear forms modulo~1, and Section~\ref{sec:dual} to Kronecker tessellations of higher-dimensional tori.

\section{Background}\label{sec:background}
\subsection{Words, substitutions and subshifts}
Let $d \geq 1$, and set  $\calA: = \{0,1, \dots, d\}$. 
The set of finite words over the alphabet~$\calA$ is the free monoid $\calA^* = \bigcup_{n\ge0} \calA^n$, endowed with the operation of concatenation. 
For a finite word $w = w_1\cdots w_n \in \calA^n$, let $|w| := n$ be the length of~$w$ and $|w|_i := \#\{1 \le k \le n : w_k = i\}$ the number of occurrences of the letter $i \in \calA$ in~$w$. 
A~word $v \in \calA^*$ is a \emph{prefix} of $w \in \calA^*$ if $w \in v \calA^*$, a \emph{suffix} of~$w$ if $w \in \calA^* v$, and a \emph{factor} $w$ if  $w \in \calA^* v\calA^*$. On the space $\calA^{\bbN}$ of one-sided infinite sequences over~$\calA$ (equipped with the product topology of the discrete topology on~$\calA$), $v\in\calA^*$ is a \emph{factor} of $w\in\calA^\mathbb{N}$ if  $w \in \calA^* v\calA^\mathbb{N}$. 

A~\emph{substitution}~$\sigma$ over the finite alphabet~$\calA$ is an endomorphism of the free monoid~$\calA^*$. 
We assume throughout the paper that all our substitutions are non-erasing, i.e., they send letters to non-empty words.
The map
\begin{equation} \label{eq:abel}
\bfl:\, \calA^* \to\bbN^{d+1}; \ w \mapsto \transp{\!(|w|_0,|w|_1,\ldots, |w|_d)}
\end{equation}
is called the \emph{abelianization map}.
The \emph{incidence matrix}~$M_\sigma$ of the substitution~$\sigma$ is the ($d{+}1) {\times} (d{+}1)$ matrix whose $(i{+}1)$st column is equal to $\bfl(\sigma(i))$ for every $i \in \calA$, i.e.,
\[
M_\sigma = (|\sigma(j)|_i)_{i,j\in\calA} \in \bbN^{(d+1)\times(d+1)}.
\]
Note that $\bfl(\sigma(w)) = M_\sigma \bfl(w)$ for all $w\in \calA^*$.
A~substitution~$\sigma$ is \emph{unimodular} if $\det M_{\sigma} = \pm 1$.

We will work in the $S$-adic framework, that is, by composing  an infinite sequence of substitutions rather than repeating a single one; see e.g.\ \cite{Berthe-Delecroix}.
Let $\bfsigma = (\sigma_n)_{n\in\bbN}$ be a sequence of substitutions over the alphabet~$\calA$.
To keep notation concise, we set $M_n := M_{\sigma_n}$ for $n \in \bbN$, and we abbreviate products of consecutive substitutions and their incidence matrices by
\[
\sigma_{[k,\ell)} := \sigma_k \sigma_{k+1} \cdots \sigma_{\ell-1} \quad \mbox{and} \quad M_{[k,\ell)} := M_k M_{k+1} \cdots M_{\ell-1} \quad (0 \le k \le \ell).
\]
The $S$-adic dynamical system $(X_{\bfsigma},\Sigma)$ directed by the sequence $\bfsigma = (\sigma_n)_{n\in {\bbN}}$ is defined by
\[
X_{\bfsigma} = \{\omega \in \calA^{\mathbb N} \,:\, \mbox{each factor of $\omega$ is contained in $L_{\bfsigma}$}\},
\]
where
\[
L_{\bfsigma}= \big\{w \in \calA^* \,:\, \mbox{$w$ is a factor of $\sigma_{[0,n)}(i)$ for some $i \in \calA$,  $n \in {\bbN}$}\big\},
\]
and with $\Sigma$ being the \emph{shift map} $(\omega_n)_{n\in\bbN} \mapsto (\omega_{n+1})_{n\in\bbN}$.
The symbolic dynamical system generated by the substitution~$\sigma$ corresponds to the constant directive sequence $(\sigma_n)_n$ with $\sigma_n =\sigma$ for all~$n$.

We say that a sequence~$\bfsigma$ has \emph{purely discrete spectrum} if the system $(X_{\bfsigma},\Sigma)$ is \emph{uniquely ergodic} (i.e., it has a unique shift-invariant measure~$\mu$), minimal, and has purely discrete measure-theoretic spectrum (i.e., the measurable eigenfunctions of the \emph{Koopman operator} $U_T: L^2(X_{\bfsigma},\Sigma,\mu) \to L^2(X_{\bfsigma},\Sigma,\mu)$, $f \mapsto f \circ \Sigma$, span $L^2(X_{\bfsigma},\Sigma,\mu))$.
 
\subsection{Discrete planes}\label{subsec:DP}
The notion of discrete plane and of faces, as recalled here, makes it possible to generalize words to higher dimensions.  Denote by $\langle \cdot, \cdot \rangle $ the usual scalar product and denote by $\{\bfe_0, \bfe_1, \dots, \bfe_d\}$ the standard basis of~$\bbR^{d+1}$.  
For any vector $\bfv \in \bbR_+^{d+1}$, we consider
\begin{equation} \label{eq:discplane}
\Gamma(\bfv) := \big\{[\mathbf{x}, i] \in \bbZ^{d+1} {\times} \calA:\, 0 \le \langle \bfv, \mathbf{x}\rangle < \langle \bfv, \mathbf{e}_i \rangle\big\}
\end{equation}
the \emph{discrete hyperplane}  approximating the hyperplane~$\bfv^\bot$ orthogonal to~$\bfv$. 
Interpreting the pair $[\mathbf{x},i] \in \bbZ^{d+1} {\times} \calA$ as the {\em pointed face} 
\[
[\mathbf{x},i] = \bigg\{\mathbf{x} + \sum_{j\in\calA\setminus\{i\}} \lambda_j  \mathbf{e}_j:\, \lambda_j \in [0,1],\, j \in \calA\setminus\{i\}\bigg\}
\]
and collections of faces as unions turns $\Gamma(\bfv)$ into a \emph{stepped hyperplane}.
In the case $d=2$, the pointed faces $[\bfx,i]$ are therefore given by the subsets
\definecolor{facecolor}{rgb}{0.8,0.8,0.8}
\[
\begin{aligned}
[\bfx,0] & = \{\bfx + \lambda \bfe_1 + \mu \bfe_2 : \lambda,\mu \in [0,1] \} =
\myvcenter{\begin{tikzpicture}[x={(0,0.25cm)}, y={(0.2165cm,-0.125cm)}, z={(-0.2165cm,-0.125cm)}]
\draw[fill=facecolor](0,0,0)--(0,1,0)--(0,1,1)--(0,0,1)--cycle;
\fill (0,0,0)circle(.6mm);\end{tikzpicture}}\,, \\
[\bfx,1] & = \{\bfx + \lambda \bfe_0 + \mu \bfe_2 : \lambda,\mu \in [0,1] \} =
\myvcenter{\begin{tikzpicture}[x={(0,0.25cm)}, y={(0.2165cm,-0.125cm)}, z={(-0.2165cm,-0.125cm)}]
\draw[fill=facecolor](0,0,0)--(0,0,1)--(1,0,1)--(1,0,0)--cycle;
\fill (0,0,0)circle(.6mm);\end{tikzpicture}}\,, \\
[\bfx,2] & = \{\bfx + \lambda \bfe_0 + \mu \bfe_1 : \lambda,\mu \in [0,1] \} =
\myvcenter{\begin{tikzpicture}[x={(0,0.25cm)}, y={(0.2165cm,-0.125cm)}, z={(-0.2165cm,-0.125cm)}]
\draw[fill=facecolor](0,0,0)--(1,0,0)--(1,1,0)--(0,1,0)--cycle;
\fill (0,0,0)circle(.6mm);\end{tikzpicture}}\,,
\end{aligned}
\]
of $\bbR^3$, where $i \in \{0,1,2\}$ is the \emph{type} of $[\bfx,i]$, and $\bfx \in \bbZ^3$ is the \emph{vector} of $[\bfx,i]$. 
(We use the coordinate system $\myvcenter{\begin{tikzpicture}[x={(0,0.25cm)}, y={(0.2165cm,-0.125cm)}, z={(-0.2165cm,-0.125cm)}]
\draw[-stealth](0,0,0)--(1,0,0)node[below=2pt,right=-1pt]{\small$\bfe_0$};
\draw[-stealth](0,0,0)--(0,1,0)node[above=1pt,right=-2pt]{\small$\bfe_1$};
\draw[-stealth](0,0,0)--(0,0,1)node[above=1pt,left=-2pt]{\small$\bfe_2$};\end{tikzpicture}}$.)
For $d=1$, discrete hyperplanes are coded by Sturmian words; see e.g. \cite{Arnoux-Ito:01,Berstel&Seebold:2002}.

More intuitively, $\Gamma(\bfv)$ can also be seen as the boundary of the union of the translated unit cubes $[0,1]^{d+1} + \mathbf{z}$, $\mathbf{z}\in\mathbb{Z}^{d+1}$, that intersect the lower half-space $\{\bfx \in \bbR^{d+1} : \langle \bfx, \bfv \rangle < 0\}$.
The set of its vertices in~$\bbZ^{d+1}$ corresponds to the classic notion of a standard arithmetic discrete plane in discrete geometry \cite{Reveilles:91}.
Observe that every discrete plane contains ``the lower half'' of the boundary of the unit cube 
\begin{equation} \label{def:U}
U := \{[\mathbf{0},i] \,:\, i \in \calA\},
\end{equation}
because the coordinates of the normal vector~$\bfv$ of a discrete plane~$\Gamma(\bfv)$ are assumed to be positive. For $d=2$ we have $U=\myvcenter{\begin{tikzpicture}[x={(0,0.25cm)}, y={(0.2165cm,-0.125cm)}, z={(-0.2165cm,-0.125cm)}] 
\draw[fill=facecolor](0,0,0)--(0,1,0)--(0,1,1)--(0,0,1)--cycle (0,0,0)--(0,0,1)--(1,0,1)--(1,0,0)--cycle (0,0,0)--(1,0,0)--(1,1,0)--(0,1,0)--cycle;
\fill (0,0,0)circle(.6mm);\end{tikzpicture}}$. 

\smallskip
Two faces $[\bfx,i], [\bfy,j] \in \bbZ^{d+1} {\times} \calA$ are called \emph{adjacent} if either $i = j$ and $\bfx{-}\bfy \in \{\pm \bfe_k \,:\, k \ne i\}$, or $i \ne j$ and $\bfx{-}\bfy \in \{\mathbf{0},  \bfe_i, {-}\bfe_j, \bfe_i{-}\bfe_j\}$, i.e., if the intersection of their geometrical realizations has dimension~$d{-}1$.  
A~set~$P$ of faces is said to be \emph{connected} if any two elements of~$P$ are connected by a chain of adjacent faces in~$P$.
Consequently, if $P$ is a connected set of faces, then the set $\{\bfx \in \bbZ^{d+1} : [\bfx,i] \in P\ \mbox{for some}\ i \in \calA\}$ is \emph{2-connected} in the following sense. 
Two vectors $\bfx, \bfy \in \bbZ^{d+1}$ are \emph{$k$-adjacent} if $\|\bfx{-}\bfy\|_\infty = 1$ and $\|\bfx{-}\bfy\|_1 \le k$. 
A~set $\calS \subseteq \bbZ^{d+1}$ is \emph{$k$-connected} if any two elements of~$\calS$ are connnected by a path of $k$-adjacent vectors in~$\calS$. 

We will use projections of pieces of stepped hyperplanes in Section~\ref{sec:LFproofs}.
More precisely, we use the map
\begin{equation} \label{eq:pid}
\pi_d:\, \bbR^{d+1} \to \bbR^d, \quad (x_0,x_1,\dots,x_d) \mapsto (x_1,\ldots,x_d). 
\end{equation}
If $P$ is a connected patch of faces, then $\{\pi_d(\bfx) : [\bfx,i] \in P\ \mbox{for some}\ i \in \calA\}$ is a $2$-connected subset of~$\bbZ^d$.
As illustration, the faces $[\mathbf{0},2]$ and $[\bfe_1{-}\bfe_2,1]$  are adjacent, the patch $P = \myvcenter{\begin{tikzpicture}[x={(0,0.25cm)}, y={(0.2165cm,-0.125cm)}, z={(-0.2165cm,-0.125cm)}]
\draw[fill=facecolor](0,-1,1)--(0,0,1)--(1,0,1)--(1,-1,1)--cycle;
\fill (0,-1,1)circle(.6mm);
\draw[fill=facecolor](0,0,0)--(1,0,0)--(1,0,1)--(0,0,1)--cycle;
\fill (0,0,0)circle(.6mm);\end{tikzpicture}}$ is connected, and the points $(0,0)$ and $(1,-1)$, constituting $\{\pi_2(\bfx) : [\bfx,i] \in P\ \mbox{for some}\ i \in \calA\}$, are $2$-connected.

\subsection{Dual substitutions} \label{subsec:dualS}
We recall the formalism of \emph{dual substitutions} introduced in~\cite{Arnoux-Ito:01} (with a slightly different definition). They will be used to generate larger and larger patches of faces living in discrete hyperplanes, which are projected to form the sets discussed in Theorem~\ref{t:SN}.
Our definitions are the same as in \cite{BBJS14}.

Let~$\sigma$ be a unimodular substitution (with incidence matrix $M_{\sigma}$) on the alphabet~$\calA$. For $[\bfx, i] \in \bbZ^{d+1} {\times} \calA$ let
\[
\EOSS[\bfx, i] := \big\{[M_\sigma^{-1} (\bfx + \bfl(s)), j] \,:\, j \in \calA,\, s\in\calA^*\ \mbox{such that $is$ is a suffix of $\sigma(j)$}\big\}.
\]
The dual substitution~$\EOSS$ can be extended to subsets of discrete hyperplanes by taking unions in the obvious way.
We obviously have the ``linearity'' $\EOSS[\bfx,i] = M_\sigma^{-1} \bfx + \EOSS([\mathbf{0},i])$, and the composition of dual substitutions is consistent with that for substitutions (see \cite{Arnoux-Ito:01}):
\begin{equation} \label{e:compdual}
\EOS(\sigma \circ \tau) = \EOS(\tau) \circ \EOSS.
\end{equation}
Moreover, by \cite{Fernique:06} (see \cite[Proposition~2.1]{BBJS14} for the statement with our definitions of $\EOS$ and~$\Gamma$), the image of a discrete hyperplane is again a discrete hyperplane:
\begin{equation} \label{e:imgplane}
\EOSS(\Gamma(\bfv)) = \Gamma(\transp{\!M}_\sigma \bfv),
\end{equation}
where each face in $\Gamma(\transp{\!M}_\sigma \bfv)$ is contained in the $\EOSS$-image of a unique face of~$\Gamma(\bfv)$. 

For more on the generation of discrete planes by iterated compositions of generalized substitutions governed by Brun algorithm, see \cite{Fernique:06,BBJS14}.

\subsection{Rauzy fractals} \label{subsec:RF}
Rauzy fractals will be used in Section~\ref{sec:dual} for producing tiles of a Kronecker triangulation whose set of vertices is $\{\mathbf{0}, \bfalpha, \dots, (N{-}1) \bfalpha\}$ for some totally irrational vector~$\bfalpha$.

\begin{figure}[ht]
\centerline{\includegraphics{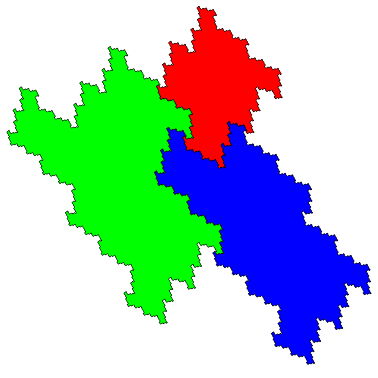}}
\caption{The subtiles of the Rauzy fractal for the substitution $\sigma(0)=2$, $\sigma(1)=012$, $\sigma(2)=12$.}
\label{fig:1}
\end{figure}

Rauzy fractals have a long history. They were introduced in \cite{Rauzy:82} in order to produce fundamental domains for actions of toral translations for subshifts generated by Pisot irreducible substitutions. Here, a~substitution is said to be \emph{Pisot irreducible} if the characteristic polynomial of its incidence matrix is the minimal polynomial of a Pisot number, i.e., a real algebraic integer whose Galois conjugates are all strictly smaller than~$1$ in modulus.
The Pisot substitution conjecture states that a subshift generated by a Pisot irreducible substitution has pure discrete spectrum \cite{AkiBBLS}. This means, in particular, if the determinant of the incidence matrix of the substitution has determinant $\pm$1 (the unimodular case), that Rauzy fractals are fundamental domains for tori (and more generally for compact abelian groups if the unimodular assumption is dropped). This can also be stated as a tiling property: Rauzy fractals are conjectured to tile periodically (up to sets of zero measure) the $d$-dimensional plane, if the substitution is defined on $d{+}1$ letters.  Moreover, Rauzy fractals can be viewed as the solution of a graph-directed iterated function system (they satisfy set equations governed by the substitution), which allows  one to derive many of their geometric and topological properties.
Rauzy fractals are indeed  proved to be compact, the closure of their interior, and have a boundary of zero measure.
An example of a Rauzy fractal is depicted in Figure~\ref{fig:1}.

The definition of Rauzy fractals has been extended  in \cite{Berthe-Steiner-Thuswaldner,thuswaldner2019boldsymbolsadic,BST:23} to the $S$-adic setting, where they are used to relate orbits of multidimensional continued fraction algorithms to given translations on a torus~$\bbT^d$ (not only ones with algebraic parameters).
Also in this setting, they form fundamental domains  for group translations of the form $\bfx \mapsto \bfx + \bfalpha$,  and  they satisfy set equations; see \eqref{e:setequation} below.
We will focus on $S$-adic sequences of substitutions provided by the Brun algorithm in Section~\ref{sec:choice}, in order to use Rauzy fractals
for exhibiting tiles for Kronecker tessellations in Section~\ref{sec:dual}.

Let $\bfsigma=(\sigma_n)_{n\in\bbN}$ be a sequence of substitutions on the alphabet $\calA = \{0,1,\dots,d\}$ with associated sequence of incidence matrices $(M_n)_{n\in\bbN}$ converging (weakly) to a vector $\bfu \in \bbR_+^{d+1}$, i.e., $\bigcap_{n\ge1} M_{[0,n)} \bbR_+^{d+1} = \bbR_+\, \bfu$.
Assume w.l.o.g.\ that $\bfu$ is normalized such that $\|\bfu\|_1 = 1$.
The \emph{Rauzy fractal} of the sequence of substitutions~$\bfsigma$ is  defined as the following subset of~$\bbR^{d+1}$:
\[
\calR := \overline{\{|p|\bfu - \bfl(p) \,:\, \mbox{$p$ is a prefix of $\sigma_{[0,n)}(j)$ for infinitely many $n\ge 1$, $j\in\calA$}\big\}}.
\]
The (level~1) \emph{subtile} of the Rauzy fractal associated with the letter $i \in \calA$ is
\[
\calR(i) := \overline{\big\{|p|\bfu - \bfl(p) \,:\, \mbox{$pi$ is a prefix of $\sigma_{[0,n)}(j)$ for infinitely many $n\ge 1$, $j\in\calA$}\big\}}.
\]
The Rauzy fractal is also a union of translations of \emph{level~$m$ subtiles}, defined by 
\[
\calR^{(m)}(i) := \overline{\big\{|\sigma_{[0,m)}(p)| \bfu - \bfl(\sigma_{[0,m)}(p)) \,:\, \mbox{$p i$ is a prefix of $\sigma_{[m,n)}(j)$ for inf.\ many $n > m$, $j\in\calA$}\big\}},
\]
and we set $\calR^{(m)} := \bigcup_{i\in\calA} \calR^{(m)}(i)$.

The subtiles of Rauzy fractals satisfy, for $0 \le m < n$ and $i \in \calA$, the set equation 
\begin{equation} \label{e:setequation}
\calR^{(m)}(i) = \bigcup_{\substack{p\in\calA^*,\,j\in\calA:\\pi\,\text{is a prefix of}\ \sigma_{[m,n)}(j)}} \Big(\big|\sigma_{[0,m)}(p)\big|\bfu - \bfl\big(\sigma_{[0,m)} (p)\big) + \calR^{(n)}(j)\Big),
\end{equation}
which is easily proved by writing prefixes $p i$ of $\sigma_{[m,h)}(k)$ as $\sigma_{[m,n)}(p') pi$, where $p'j$ is a prefix of $\sigma_{[n,h)}(k)$ and $pi$ is a prefix of $\sigma_{[m,n)}(j)$ for some $j \in \calA$; see e.g.\ the proof of \cite[Lemma~4.4]{BST:23} or \cite[Section 3.7.1]{thuswaldner2019boldsymbolsadic} for more details.
A~particular case of \eqref{e:setequation} is
\begin{equation} \label{e:setequation0}
\calR(i) = \bigcup_{\substack{p\in\calA^*,\,j\in\calA:\\pi\,\text{is a prefix of}\ \sigma_{[0,m)}(j)}} \big(|p|\bfu - \bfl(p) + \calR^{(m)}(j)\big).
\end{equation}

Note that our definition of Rauzy fractals agrees, up to changing signs, with \cite[Definition~2.7]{BST:23} because $\bfl(p) - |p|\bfu$ is the projection of the vector~$\bfl(p)$ along the line $\bbR \bfu$ on the hyperplane~$\mathbf{1}^\perp$, with $\mathbf{1} := \sum_{i\in\calA} \bfe_i$.
However, we have chosen to define the subtiles $\calR^{(m)}(i)$ directly as (small) subsets of~$\calR$, avoiding the multiplication by~$M_{[0,m)}$ and projection that are required in the set equation of \cite[Lemma~4.4]{BST:23}.

By applying the projection~$\pi_d$ (defined in \eqref{eq:pid}) to \eqref{e:setequation0} and considering the obtained sets as subsets of~$\bbT^d$, we will obtain in Section~\ref{sec:dual} the tessellations for the translation by $\bfalpha = \pi_d(\bfu)$ that we are looking for.
Conditions for the union in the set equation being disjoint up to sets of measure zero (in~$\mathbf{1}^\perp$), and for $\bigcup_{i\in\calA} \pi_d(\calR(i))$ forming a partition of~$\bbT^d$ up to sets of measure zero, are given in \cite{Berthe-Steiner-Thuswaldner,BST:23}, in particular for the Brun and transposed Brun substitutions introduced in Section~\ref{sec:choice}.
Note that $\bfalpha = \pi_d(\bfu)$ and $\|\bfu\|_1 = 1$ means that $\|\bfalpha\|_1 \le 1$. 
In Remark~\ref{rem:order} below, we explain why this does not impose restrictions on~$\bfalpha$ for Theorem~\ref{theo:triangulation}.

In all that follows, partitions are defined up to sets of zero measure.  Let $\bfsigma=(\sigma_n)_{n\in\bbN}$ be a sequence of substitutions.  
If $\{\pi_d(\calR(i)) : i \in \calA\}$ forms a partition of~$\bbT^d$, then the $S$-adic dynamical system  $(X_{\bfsigma},\Sigma)$ directed by the sequence of substitution $\bfsigma$  is given by the coding of the translation by $\bfalpha$ on~$\bbT^d$ with respect to this partition and has therefore purely discrete spectrum \cite{Berthe-Steiner-Thuswaldner}. 
This is expected to hold for Rauzy fractals of irreducible Pisot substitutions (and constitutes the well known Pisot conjecture for substitutions \cite{AkiBBLS}, and also for many sequences of substitutions ($S$-adic Pisot conjecture). 
In particular, in Section~\ref{sec:dual}, we use the fact that the Brun algorithm generates generically $S$-adic systems (via Brun substitutions) that have purely discrete spectrum in dimension $d=2,3$. 

\section{Brun substitutions}
\label{sec:choice}
Brun's algorithm \cite{Bru58} is one of the classical multidimensional generalizations of the regular continued fraction expansion. 
Like the famous Jacobi--Perron algorithm, it is defined as a piecewise fractional map according the formalism developed in \cite{Bre81,Schweiger:00,Lagarias:93}. This algorithm generates  (in dimension $d=2$) a sequence of simultaneous rational approximations to a given pair of points (where simultaneous means that each of these approximations is a vector of rational numbers having the same denominator). It is also closely related to the modified Jacobi--Perron algorithm introduced by Podsypanin \cite{POD77}, which is a two-point extension of the Brun algorithm. It is shown to be strongly convergent almost everywhere with exponential rate \cite{FUKE96,Schratzberger:98,Meester,Broise} in dimension $d=2$ and has an invariant ergodic probability measure equivalent to the Lebesgue measure which is known explicitly \cite{Arnoux-Nogueira}. We know from \cite{Barge:16,BBJS14} that Brun substitutions (corresponding to periodic orbits in the Brun algorithm) have pure discrete spectrum. 

We consider here the ordered additive version of Brun algorithm for arbitrary dimension $d\ge 2$. In its linear form, it can be defined on vectors of $\mathbb{R}^{d+1}_+$, whose coordinates are ordered descendingly, by subtracting the second coordinate from the first one and reordering the coordinates descendingly again. The interest of working with the additive version of the algorithm is that we will recover a finite set of associated substitutions, as described below.

Let $\calA = \{0,1,\dots,d\}$, and pick $\bfu^{(0)} = \big(u_i^{(0)}\big)_{i\in\calA} \in \bbR_+^{d+1}$ with $u_0^{(0)} > u_1^{(0)} > \cdots > u_d^{(0)} > 0$.
For $n\ge 0$, given $\bfu^{(n)} = \big(u_i^{(n)}\big)_{i\in\calA}$, $n \ge 0$, define $\bfu^{(n+1)}$ recursively as the ordered version of the vector $\transp{\!\big(}u_0^{(n)}-u_1^{(n)},u_1^{(n)},\dots,u_d^{(n)}\big)$.
In terms of matrices, this can be described as follows. Set
\begin{equation} \label{e:defB}
B_0 := \begin{pmatrix}1&1&0&\cdots&0 \\[.25ex] 0&1&0&\cdots&0 \\[-1ex] 0&0&1&\ddots&\vdots \\[-1ex] \vdots&\vdots&\ddots&\ddots&0 \\[.25ex] 0&0&\cdots&0&1\end{pmatrix} \quad\hbox{and}\quad B_k := B_0 P_k \quad (1 \le k \le d),
\end{equation}
where $P_k = (p_{i,j})_{i,j\in\calA}$ is the permutation matrix defined by $p_{0,k} = 1$, $p_{i,i-1} = 1$ for $1 \le i \le k$, $p_{i,i} = 1$ for $k < i \le d$, $p_{i,j} = 0$ otherwise. Then
\begin{equation} \label{e:Bu}
\bfu^{(n+1)} = B_{i_n}^{-1}\, \bfu^{(n)} \quad \mbox{with} \quad \ i_n = \begin{cases}0 & \mbox{if}\hskip1.2cm u_0^{(n)}-u_1^{(n)} > u_1^{(n)}, \\ k & \mbox{if}\ u_{k}^{(n)} > u_0^{(n)}-u_1^{(n)} > u_{k+1}^{(n)},\ 1 \le k < d, \\
d & \mbox{if}\ u_{d}^{(n)} > u_0^{(n)}-u_1^{(n)} .\end{cases}
\end{equation}
Note that $B_k^{-1} = P_k^{-1} B_0^{-1}$, where $B_0^{-1}$ subtracts the second row from the first and $P_k^{-1}$ permutes the first $k{+}1$ rows according to the cycle $0 \mapsto k \mapsto (k{-}1) \mapsto \cdots \mapsto 1 \mapsto 0$; the matrix~$B_k$ is obtained from~$B_0$ by permuting the first $k{+}1$ columns according to this cycle. 
We stress the fact that the matrices $B_k$ are non-negative, which is needed to associate substitutions with them.
For $d=3$, we have
\[
B_0 = \begin{pmatrix}1&1&0&0\\0&1&0&0\\0&0&1&0\\0&0&0&1\end{pmatrix},\
B_1 = \begin{pmatrix}1&1&0&0\\1&0&0&0\\0&0&1&0\\0&0&0&1\end{pmatrix},\
B_2 = \begin{pmatrix}1&0&1&0\\1&0&0&0\\0&1&0&0\\0&0&0&1\end{pmatrix},\
B_3 = \begin{pmatrix}1&0&0&1\\1&0&0&0\\0&1&0&0\\0&0&1&0\end{pmatrix}.
\]

If $\bfu$ has rationally independent coordinates, then the sequences $(\bfu^{(n)})_{n\in\bbN}$ and $(i_n)_{n\in\bbN}$ are well defined, and we call $(i_n)_{n\in\bbN}$ the \emph{Brun expansion} of~$\bfu$.
By \cite[Proposition~3.5.5]{thuswaldner2019boldsymbolsadic}, under mild and natural assumptions on the Brun expansion $(i_n)_{n\in\bbN}$ of $\bfu$, we have \emph{weak convergence} in the sense that 
\begin{equation}\label{eq:weakC}
\bbR_+ \bfu = \bigcap_{n\ge0} B_{i_0} B_{i_1} \cdots B_{i_n} \bbR_+^{d+1}.
\end{equation}

\begin{example}
If $\bfu = \transp{\!(}1,\beta^{-1}, \beta^{-2})$, with $\beta \approx 3.21$ being the dominant Pisot cubic root of $x^3 - 3x^2 - x + 1$, then $i_0i_1\cdots = 2202(201)^\infty$ is an eventually periodic sequence satisfying \eqref{eq:weakC}.
\end{example}

We relate two sets of substitutions to the Brun algorithm. The first set is used for generating discrete hyperplanes~$\Gamma(\bfu)$ (see \eqref{eq:discplane} and Section~\ref{sec:LFproofs}), the second one is used for approximating lines and providing  fundamental domains for toral translations (which will be exploited in Section~\ref{sec:dual}).

The \emph{Brun substitutions} are defined by
\[
\sBrun_0:\, \left\{\begin{aligned}0&\mapsto 0,\\ 1&\mapsto 10,\\ i&\mapsto i,\ 2 \le i \le d,\end{aligned}\right. \qquad 
\sBrun_k := \sBrun_0 \circ \varrho_k, \ \mbox{with}\ 
\varrho_k:\, \left\{\begin{aligned}i&\mapsto i{+}1,\ 0 \le i <k,\\ k&\mapsto 0,\\ i&\mapsto i,\ k<i\le d,\end{aligned}\right. \quad (1 \le k\le d). 
\]
It is easily checked that $\sBrun_k$ has incidence matrices $M_{\sBrun_k} = B_0 P_k = B_k$. The \emph{transposed Brun substitutions} are defined~by
\[
\tBrun_0:\, \left\{\begin{aligned}0&\mapsto 01,\\ i&\mapsto i,\ 1 \le i \le d,\end{aligned}\right. \qquad 
\tBrun_k := \transp{\!\varrho}_k \circ \tBrun_0,\ \mbox{with}\ 
\transp{\!\varrho}_k:\, \left\{\begin{aligned}0 & \mapsto k,\\ i&\mapsto i{-}1,\ 1 \le i \le k,\\ i&\mapsto i,\ k<i\le d,\end{aligned}\right. \quad (1 \le k\le d). 
\]
In this case, $\tBrun_k$ has incidence matrix $M_{\tBrun_k} = \transp{\!P_{k}} \transp{\!B_0} = \transp{\!B_k}$.
For $d=1$, this means that
\[
\sBrun_0:\, \left\{\begin{aligned}0&\mapsto 0,\\ 1&\mapsto 10,\end{aligned}\right. \quad
\sBrun_1 = \tBrun_1:\, \left\{\begin{aligned}0&\mapsto 10,\\ 1&\mapsto 0,\end{aligned}\right. \quad
\tBrun_0:\, \left\{\begin{aligned}0&\mapsto 01,\\ 1&\mapsto 1,\end{aligned}\right.
\]
hence, for $d=1$ the Brun substitutions belong to the well-studied family of Sturmian substitutions  \cite{Berstel&Seebold:2002}.
For $d=2$, we have
\[
\begin{aligned}
\sBrun_0:\, & \left\{\begin{aligned}0&\mapsto 0,\\ 1&\mapsto 10,\\ 2&\mapsto 2,\end{aligned}\right. & 
\sBrun_1:\, & \left\{\begin{aligned}0&\mapsto 10,\\ 1&\mapsto 0,\\ 2&\mapsto 2, \end{aligned}\right. & 
\sBrun_2:\, & \left\{\begin{aligned}0&\mapsto 10,\\ 1&\mapsto 2,\\ 2&\mapsto 0, \end{aligned}\right. \\
\tBrun_0:\, & \left\{\begin{aligned}0&\mapsto 01,\\ 1&\mapsto 1,\\ 2&\mapsto 2,\end{aligned}\right. & 
\tBrun_1:\, & \left\{\begin{aligned}0&\mapsto 10,\\ 1&\mapsto 0,\\ 2&\mapsto 2,\end{aligned}\right. & 
\tBrun_2:\ & \left\{\begin{aligned}0&\mapsto 20,\\ 1&\mapsto 0,\\ 2&\mapsto 1.\end{aligned}\right.
\end{aligned}
\]
For $d=2$, the geometric representations of the dual substitutions of~$\tBrun_k$ are given by
\begin{align*}
\definecolor{facecolor}{rgb}{0.8,0.8,0.8}
\EOS(\tBrun_0) &: \left\{\hspace{-5pt}
    \begin{tabular}{rcl}%
    \myvcenter{\begin{tikzpicture}[x={(0,0.2cm)}, y={(0.173cm,-0.1cm)}, z={(-0.173cm,-0.1cm)}]
    \draw[fill=facecolor](0, 0, 0) -- (0, 1, 0) -- (0, 1, 1) -- (0, 0, 1) -- cycle;
    \fill (0,0,0)circle(.6mm);\end{tikzpicture}}
     & \myvcenter{$\mapsto$} &
    \myvcenter{\begin{tikzpicture}[x={(0,0.2cm)}, y={(0.173cm,-0.1cm)}, z={(-0.173cm,-0.1cm)}]
    \draw[fill=facecolor, shift={(0,1,0)}](0, 0, 0) -- (0, 1, 0) -- (0, 1, 1) -- (0, 0, 1) -- cycle;
    \draw[thick, densely dotted] (0,0,0) -- (0,1,0);
    \fill (0,0,0)circle(.6mm);\end{tikzpicture}} \\
    \myvcenter{\begin{tikzpicture}[x={(0,0.2cm)}, y={(0.173cm,-0.1cm)}, z={(-0.173cm,-0.1cm)}]
    \draw[fill=facecolor](0, 0, 0) -- (0, 0, 1) -- (1, 0, 1) -- (1, 0, 0) -- cycle;
    \fill (0,0,0)circle(.6mm);\end{tikzpicture}}
     & \myvcenter{$\mapsto$} &
    \myvcenter{\begin{tikzpicture}[x={(0,0.2cm)}, y={(0.173cm,-0.1cm)}, z={(-0.173cm,-0.1cm)}]
    \draw[fill=facecolor](0, 0, 0) -- (0, 1, 0) -- (0, 1, 1) -- (0, 0, 1) -- cycle;
    \draw[fill=facecolor](0, 0, 0) -- (0, 0, 1) -- (1, 0, 1) -- (1, 0, 0) -- cycle;
    \fill (0,0,0)circle(.6mm);\end{tikzpicture}} \\
    \myvcenter{\begin{tikzpicture}[x={(0,0.2cm)}, y={(0.173cm,-0.1cm)}, z={(-0.173cm,-0.1cm)}]
    \draw[fill=facecolor](0, 0, 0) -- (0, 1, 0) -- (1, 1, 0) -- (1, 0, 0) -- cycle;
    \fill (0,0,0)circle(.6mm);\end{tikzpicture}}
     & \myvcenter{$\mapsto$} &
    \myvcenter{\begin{tikzpicture}[x={(0,0.2cm)}, y={(0.173cm,-0.1cm)}, z={(-0.173cm,-0.1cm)}]
    \draw[fill=facecolor](0, 0, 0) -- (0, 1, 0) -- (1, 1, 0) -- (1, 0, 0) -- cycle;
    \fill (0,0,0)circle(.6mm);\end{tikzpicture}}
    \end{tabular}\right.
&
\EOS(\tBrun_1) &: \left\{\hspace{-5pt}
    \begin{tabular}{rcl}%
    \myvcenter{\begin{tikzpicture}[x={(0,0.2cm)}, y={(0.173cm,-0.1cm)}, z={(-0.173cm,-0.1cm)}]
    \draw[fill=facecolor](0, 0, 0) -- (0, 1, 0) -- (0, 1, 1) -- (0, 0, 1) -- cycle;
    \fill (0,0,0)circle(.6mm);\end{tikzpicture}}
     & \myvcenter{$\mapsto$} &
    \myvcenter{\begin{tikzpicture}[x={(0,0.2cm)}, y={(0.173cm,-0.1cm)}, z={(-0.173cm,-0.1cm)}]
    \draw[fill=facecolor](0, 0, 0) -- (0, 1, 0) -- (0, 1, 1) -- (0, 0, 1) -- cycle;
    \draw[fill=facecolor](0, 0, 0) -- (0, 0, 1) -- (1, 0, 1) -- (1, 0, 0) -- cycle;
    \fill (0,0,0)circle(.6mm);\end{tikzpicture}} \\
    \myvcenter{\begin{tikzpicture}[x={(0,0.2cm)}, y={(0.173cm,-0.1cm)}, z={(-0.173cm,-0.1cm)}]
    \draw[fill=facecolor](0, 0, 0) -- (0, 0, 1) -- (1, 0, 1) -- (1, 0, 0) -- cycle;
    \fill (0,0,0)circle(.6mm);\end{tikzpicture}}
     & \myvcenter{$\mapsto$} &
    \myvcenter{\begin{tikzpicture}[x={(0,0.2cm)}, y={(0.173cm,-0.1cm)}, z={(-0.173cm,-0.1cm)}]
    \draw[fill=facecolor, shift={(0,1,0)}](0, 0, 0) -- (0, 1, 0) -- (0, 1, 1) -- (0, 0, 1) -- cycle;
    \draw[thick, densely dotted] (0,0,0) -- (0,1,0);
    \fill (0,0,0)circle(.6mm);\end{tikzpicture}} \\
    \myvcenter{\begin{tikzpicture}[x={(0,0.2cm)}, y={(0.173cm,-0.1cm)}, z={(-0.173cm,-0.1cm)}]
    \draw[fill=facecolor](0, 0, 0) -- (0, 1, 0) -- (1, 1, 0) -- (1, 0, 0) -- cycle;
    \fill (0,0,0)circle(.6mm);\end{tikzpicture}}
     & \myvcenter{$\mapsto$} &
    \myvcenter{\begin{tikzpicture}[x={(0,0.2cm)}, y={(0.173cm,-0.1cm)}, z={(-0.173cm,-0.1cm)}]
    \draw[fill=facecolor](0, 0, 0) -- (0, 1, 0) -- (1, 1, 0) -- (1, 0, 0) -- cycle;
    \fill (0,0,0)circle(.6mm);\end{tikzpicture}}
    \end{tabular}\right.
&
\EOS(\tBrun_2) &: \left\{\hspace{-5pt}
    \begin{tabular}{rcl}%
    \myvcenter{\begin{tikzpicture}[x={(0,0.2cm)}, y={(0.173cm,-0.1cm)}, z={(-0.173cm,-0.1cm)}]
    \draw[fill=facecolor](0, 0, 0) -- (0, 1, 0) -- (0, 1, 1) -- (0, 0, 1) -- cycle;
    \fill (0,0,0)circle(.6mm);\end{tikzpicture}}
     & \myvcenter{$\mapsto$} &
    \myvcenter{\begin{tikzpicture}[x={(0,0.2cm)}, y={(0.173cm,-0.1cm)}, z={(-0.173cm,-0.1cm)}]
    \draw[fill=facecolor](0, 0, 0) -- (0, 1, 0) -- (0, 1, 1) -- (0, 0, 1) -- cycle;
    \draw[fill=facecolor](0, 0, 0) -- (0, 0, 1) -- (1, 0, 1) -- (1, 0, 0) -- cycle;
    \fill (0,0,0)circle(.6mm);\end{tikzpicture}} \\
    \myvcenter{\begin{tikzpicture}[x={(0,0.2cm)}, y={(0.173cm,-0.1cm)}, z={(-0.173cm,-0.1cm)}]
    \draw[fill=facecolor](0, 0, 0) -- (0, 0, 1) -- (1, 0, 1) -- (1, 0, 0) -- cycle;
    \fill (0,0,0)circle(.6mm);\end{tikzpicture}}
     & \myvcenter{$\mapsto$} &
    \myvcenter{\begin{tikzpicture}[x={(0,0.2cm)}, y={(0.173cm,-0.1cm)}, z={(-0.173cm,-0.1cm)}]
    \draw[fill=facecolor](0, 0, 0) -- (0, 1, 0) -- (1, 1, 0) -- (1, 0, 0) -- cycle;
    \fill (0,0,0)circle(.6mm);\end{tikzpicture}} \\
    \myvcenter{\begin{tikzpicture}[x={(0,0.2cm)}, y={(0.173cm,-0.1cm)}, z={(-0.173cm,-0.1cm)}]
    \draw[fill=facecolor](0, 0, 0) -- (0, 1, 0) -- (1, 1, 0) -- (1, 0, 0) -- cycle;
    \fill (0,0,0)circle(.6mm);\end{tikzpicture}}
     & \myvcenter{$\mapsto$} &
    \myvcenter{\begin{tikzpicture}[x={(0,0.2cm)}, y={(0.173cm,-0.1cm)}, z={(-0.173cm,-0.1cm)}]
    \draw[fill=facecolor, shift={(0,1,0)}](0, 0, 0) -- (0, 1, 0) -- (0, 1, 1) -- (0, 0, 1) -- cycle;
    \draw[thick, densely dotted] (0,0,0) -- (0,1,0);
    \fill (0,0,0)circle(.6mm);\end{tikzpicture}}
    \end{tabular}\right. \\
\end{align*}

By~\eqref{e:imgplane}, we have $\EOS(\tBrun_k)(\Gamma(\bfu)) = \Gamma(B_k \bfu)$ and thus
\[
\EOS(\tBrun_{i_n} \circ \cdots \circ \tBrun_{i_0})(\Gamma(\bfu^{(n+1)})) = \Gamma(B_{i_0} \cdots B_{i_n}\bfu^{(n+1)}) = \Gamma(\bfu).
\]
In Section  \ref{subsec:PT} we apply $\EOS(\tBrun_{i_n} \circ \cdots \circ \tBrun_{i_0})$ to the lower half unit cube~$U$ defined in \eqref{def:U}.
The following proposition shows that this generates a connected set of faces of the discrete hyperplane~$\Gamma(\bfu)$.

\begin{proposition} \label{p:connected}
Let $\sigma$ be a product of transposed Brun substitutions over the alphabet $\{0,\dots,d\}$, $d \ge 1$.
Then the patch $\EOSS(U)$ is connected and $\{\pi_d(\bfx) : [\bfx,0] \in \EOSS(U)\}$ is 2-connected. 
\end{proposition}

\begin{proof}
This is a well known property of Sturmian substitutions for $d=1$ (see e.g. \cite{BEIR}) and was proved for $d=2$ in \cite{BBJS14}.
We consider general $d \ge 1$.
  
We show that, for each product of transposed Brun substitutions~$\sigma$, the set of faces $\EOSS(U)$ is connected and a union of translates of 
\[
U_i := \{[\mathbf{0},j] \,:\, 0 \le j \le i\} \qquad (i \in \calA),
\]
by induction on the number of substitutions in the product.
This is true when $\sigma$ is the identity.

Assume that $\EOSS(U)$ is connected and a union of translates of~$U_i$'s, and consider $\EOS(\tBrun_k) \circ \EOSS(U) = \EOS(\sigma \circ \tBrun_k)(U)$.
We have
\[
M_{\tBrun_k}^{-1} \bfe_i = \begin{cases}\bfe_0-\bfe_1 & \mbox{if}\ i = k, \\ \bfe_{i+1} & \mbox{if}\ i < k, \\ \bfe_i & \mbox{if}\ i > k,\end{cases} \quad (i,k \in \calA),
\]
thus
\[
\EOS(\tBrun_0)(U_i) = \begin{cases}\{[\bfe_1,0]\} & \mbox{if}\ i = 0, \\ U_i \cup \{[\bfe_1,0]\} & \mbox{if}\ i \ge 1,\end{cases} \quad 
\EOS(\tBrun_k)(U_i) = \begin{cases}U_{i+1} & \mbox{if}\ i < k, \\ U_i \cup \{[\bfe_1,0]\} & \mbox{if}\ i \ge k,\end{cases} \quad (k \ge 1). 
\]
This implies that $\EOS(\sigma \circ \tBrun_k)(U)$ is a union of $U_i$'s. 
To show that $\EOS(\sigma \circ \tBrun_k)(U)$ is connected, it suffices to note that $\EOS(\tBrun_k)(U_i)$ is connected for all $i \in \calA$ and to prove that, for all adjacent faces $[\bfx,i]$ and $[\bfy,j]$ of $\EOSS(U)$ with $\bfx \ne \bfy$, some face of $M_{\tBrun_k}^{-1} \bfx + \EOS(\tBrun_k)(U_i)$ is adjacent to some face of $M_{\tBrun_k}^{-1} \bfy + \EOS(\tBrun_k)(U_j)$. 
Note that we cannot have $\bfy {-} \bfx \in \{\bfe_j, -\bfe_i\}$ because the faces $[\bfx,i]$ and $[\bfy,j]$ lie in the same discrete hyperplane, thus we only have to consider the cases $\bfy {-} \bfx = \bfe_h$, $h \ne i = j$, and $\bfy {-} \bfx = \bfe_j {-} \bfe_i$, $i \ne j$.
By translation invariance and symmetry, we can assume w.l.o.g.\ that $\bfx = \mathbf{0}$. 
If $\bfy = \bfe_h$ and $h \ne i = j$, then we have the following adjacent faces in $\EOS(\tBrun_k)(U_i)$ and $M_{\tBrun_k}^{-1} \bfy + \EOS(\tBrun_k)(U_j)$, depending on relations between $h$, $i$, and~$k$:
\[
\begin{aligned}
h < k: & &  [\mathbf{0},0] & \in \EOS(\tBrun_k)(U_i), & [\bfe_{h+1},0] & \in M_{\tBrun_k}^{-1} \bfe_h + \EOS(\tBrun_k)(U_i), \\
h > k,\, k + i > 0: & &  [\mathbf{0},0] & \in \EOS(\tBrun_k)(U_i), & [\bfe_h,0] & \in M_{\tBrun_k}^{-1} \bfe_h + \EOS(\tBrun_k)(U_i), \\
h > k = i = 0: & &  [\bfe_1,0] & \in \EOS(\tBrun_0)(U_0), & [\bfe_h {+} \bfe_1,0] & \in M_{\tBrun_0}^{-1} \bfe_h + \EOS(\tBrun_0)(U_0), \\
h = k \ne i: & &  [\mathbf{0},1] & \in \EOS(\tBrun_k)(U_i), & [\bfe_0{-}\bfe_1,0] & \in M_{\tBrun_k}^{-1} \bfe_k + \EOS(\tBrun_k)(U_i).
\end{aligned}   
\]
If $\bfy = \bfe_j{-}\bfe_i$ and $i < j$, then we have the following cases:
\[
\begin{aligned}
i < j < k: & &  [\mathbf{0},i{+}1] & \in \EOS(\tBrun_k)(U_i), & [\bfe_{j+1}{-}\bfe_{i+1},j{+}1] & \in M_{\tBrun_k}^{-1} (\bfe_j{-}\bfe_i) + \EOS(\tBrun_k)(U_j), \\
i < k < j: & &  [\mathbf{0},i{+}1] & \in \EOS(\tBrun_k)(U_i), & [\bfe_j{-}\bfe_{i+1},j] & \in M_{\tBrun_k}^{-1} (\bfe_j{-}\bfe_i) + \EOS(\tBrun_k)(U_j), \\
k < i < j: & &  [\mathbf{0},i] & \in \EOS(\tBrun_k)(U_i), & [\bfe_j{-}\bfe_i,j] & \in M_{\tBrun_k}^{-1} (\bfe_j{-}\bfe_i) + \EOS(\tBrun_k)(U_j), \\
i = k < j: & &  [\bfe_1,0] & \in \EOS(\tBrun_k)(U_k), & [\bfe_j{-}\bfe_0{+}\bfe_1,j] & \in M_{\tBrun_k}^{-1} (\bfe_j{-}\bfe_k) + \EOS(\tBrun_k)(U_j), \\
i < k = j: & &  [\mathbf{0},i{+}1] & \in \EOS(\tBrun_k)(U_i), & [\bfe_0{-}\bfe_{i+1},0] & \in M_{\tBrun_k}^{-1} (\bfe_k{-}\bfe_i) + \EOS(\tBrun_k)(U_k).
\end{aligned}   
\]
The case $\bfy = \bfe_j{-}\bfe_i$, $i > j$, is symmetric.
This proves that $\EOS(\sigma \circ \tBrun_k)(U)$ is connected, thus $\EOSS(U)$ is connected and a union of translates of $U_i$'s for all products of transposed Brun substitutions~$\sigma$. 

Since connectedness of the set of faces $\EOSS(U)$ implies 2-connectedness of the set $\{\bfx \in \bbZ^{d+1} : [\bfx,i] \in \EOSS(U)\ \mbox{for some}\ i \in \calA\} = \{\bfx \in \bbZ^{d+1} : [\bfx,0] \in \EOSS(U)\}$ and 2-connectedness is preserved by the projection~$\pi_d$, this proves the lemma.
\end{proof}

\begin{remark}
The subsets of $\bbZ^2$ given by transposed Brun substitutions need not be 1-connected. 
For example, consider $\sigma = \tBrun_0^2 \circ \tBrun_1 \circ \tBrun_2$ with $d=2$. 
Then 
\[
\begin{gathered}
\sigma(0) = 21011, \quad \sigma(1) = 1011, \quad \sigma(2) = 011, \\
\EOSS(U) = \big(\big\{\mathbf{0}, \transp{\!(0,1,-1)}, \transp{\!(0,2,-2)}\big\} + U\big) \cup \{[\transp{\!(0,0,1)},0], [\transp{\!(0,0,1)},1], [\transp{\!(0,1,0)},0]\},
\end{gathered}
\]
thus 
\[
\{\pi_2(\bfx) : [\bfx,0] \in \EOSS(U)\} = \{(0,0), (0,1), (1,-1), (1,0), (2,-2)\}.
\]
\end{remark}

For $d = 2$, Brun substitutions as well as their transposes have strong Pisot properties, such as proved in \cite{AD13}: If $i_1\cdots i_n \in \{0,1,2\}^n$, then the product $B_{i_1} \cdots B_{i_n}$ has a characteristic polynomial that is the minimal polynomial of a Pisot number if and only if $i_k = 2$ at least once. Consequently, $\beta_{i_1} \circ \cdots \circ \beta_{i_n}$ and $\tBrun_{i_n} \circ \cdots \circ \tBrun_{i_1}$ are irreducible Pisot substitutions in this case.
Moreover, we know from \cite[Theorem~5.4~(1)]{BBJS14} that $\EOS(\tBrun_{i_n} \circ \cdots \circ \tBrun_{i_1})(U)$ contains arbitrarily large balls of a discrete hyperplane provided that the Brun expansion $(i_n)_n$ contains infinitely many~$2$s, which is the case for all totally irrational~$\bfalpha$ by \cite{Bru58}; this will be used in the proof of Theorem~\ref{t:SN}. The following  result, which  holds for both types  of substitutions (transposed and not transposed ones), will be used in Remark \ref{rem:algebraic} for transposed  Brun substitutions.

\begin{lemma} \label{l:BrunPDS}
Let $d \ge 1$.
If $\sigma$ is a product of Brun substitutions or transposed Brun substitutions and $\sigma$ is an irreducible Pisot substitution, then $\{\pi_d(\bfx): [\bfx,0] \in \EOS(\sigma^n)(U)\}$ contains arbitrarily large balls of~$\bbZ^d$ as $n\to\infty$.
\end{lemma}

\begin{proof}
The substitution $\sigma$ has purely discrete spectrum by \cite[Theorem 3.10]{Barge:16}.
In view of~\cite[Lemma~4.9]{BST:23} this implies that $\sigma$ satisfies the so-called geometric coincidence condition (see e.g.~\cite[Definition~4.5]{BST:23}), which ensures that $\{\pi_d(\bfx): [\bfx,0] \in \EOS(\sigma^n)(U)\}$ contains arbitrarily large balls.
\end{proof}

Examples of irreducible Pisot substitutions in arbitrary dimension are
\[
\sBrun_0 \circ \sBrun_d: \left\{\begin{aligned}0&\mapsto 100,\\ i &\mapsto i{+}1,\ 1 \le i < d,\\ d&\mapsto 0,\end{aligned}\right. \quad \mbox{and} \quad \tBrun_d \circ \tBrun_0: \left\{\begin{aligned}0&\mapsto d00,\\ i &\mapsto i{-}1,\ 1 \le i \le d.\end{aligned}\right.
\] 
Indeed, their adjacency matrices are companion matrices of the polynomial $x^{d+1}-2x^d-1$, which is the minimal polynomial of a Pisot number. (The polynomial has no root of absolute value $\le 1{+}\varepsilon$ for all sufficiently small $\varepsilon > 0$ by Rouch\'e's theorem and also no root of absolute value 1 by elementary calculations.) 
Note that these substitutions are also (up to renaming of letters and taking mirror images) so-called beta-substitutions, and that the root of $x^{d+1}-2x^d-1$ satisfies the so-called weak finiteness property~(W) by \cite[Theorem~4]{ARS:04}; see also \cite{Barge:2018}. This allows one to recover that they have purely discrete spectrum; see also Lemma~\ref{l:BrunPDS}.

For $d=3$, we have a generic Pisot property by \cite[Proposition~10.13]{ABMST:19}, which we do not expect to hold in high dimension by \cite{BST21}.
More precisely, all the properties required in Proposition~\ref{prop:tilingBrun} below hold.

\begin{proposition}[{\cite[Theorem~3.10]{Berthe-Steiner-Thuswaldner}, \cite[Lemma~5.11 and Theorem~6.7]{BST:23}}] \label{theo:RFBrun}
For almost all $\bfu = (u_0,u_1,\dots,u_d) \in \bbR^{d+1}$, $d \in \{2,3\}$, the Rauzy fractals~$\calR$ generated by Brun substitutions (as well as their level~$m$ subtiles $\calR^{(m)}(i)$, $i \in \calA$) are compact and the closure of their interior, the union in the set equation~\eqref{e:setequation0} is disjoint for all $m \ge 1$, $i \in \calA$, $\bigcup_{i\in\calA} \pi_d(\calR(i))$ forms a partition of~$\bbT^d$, and the diameter of~$\calR^{(m)}$ tends to~$0$ as $m\to\infty$. 
\end{proposition}

\section{Kronecker linear forms and distances on the unit circle}\label{sec:LFproofs}
As an analogue of the two-distance theorem, we consider the following problem: 
Given a (totally irrational) vector $\bfalpha \in \bbR^d$,  we want to find ``nice'' sets of integer vectors $\calS \subset \bbZ^d$ such that  the set of points $\{\langle \bfalpha, \bfx \rangle \bmod 1 : \bfx \in \calS\}$ partitions the interval $[0,1]$  into intervals with $d{+}1$ lengths. 
This aims at generalizing the case where there are two lengths in the classical setting of the Kronecker sequence $(n\alpha)_n$ with $d=1$; see  Figure \ref{fig:coding2d} and Section~\ref{subsec:ex:CF} for an illustration.

\subsection{The case of $d{+}1$ lengths} \label{sec:case}
Before describing our strategy, let us translate the problem into a question about finite words and matrices. 
We assume that $\bfalpha \in \bbR_+^d$ is totally irrational. Consider a finite set $\calS \subset \bbZ^d$ such that $\{\langle \bfalpha, \bfx \rangle : \bfx \in \calS\}$ partitions the torus $\bbR/\bbZ$ into intervals with $d{+}1$ lengths.  
Let us make this set of points live in  a $(d{+}1)$-dimensional space, by adding an extra coordinate corresponding to the integer that we have to add to $\langle \bfalpha, \bfx \rangle$ in order to be in the interval $[0,1)$, for $\bfx \in \calS$.
Instead of $\bfalpha = (\alpha_1,\dots,\alpha_d) \in \bbR_+^d$ and $\calS \subset \bbZ^d$, we thus consider $\bfu = (1,\alpha_1,\dots,\alpha_d) \in \bbR_+^{d+1}$ and $\bfS \subset \bbZ^{d+1}$ with $\langle \bfu, \bfx \rangle \in [0,1)$ for all $\bfx \in \bfS$.  
Hence, if $\bfx = (x_1,\dots,x_d)  \in \calS$, then $(-\lfloor \langle \bfalpha, \bfx \rangle \rfloor, x_1,\dots,x_d) \in \bfS$. We assume further that $\mathbf{0} \in \calS$. We now order the vectors $\bfx \in \bfS$ with respect to the height $\langle \bfu, \bfx\rangle$, i.e., $\bfS = \{\bfx_k : 0 \le n < N\}$ such that 
\begin{equation} \label{eq:ordering}
0 = \langle \bfu, \bfx_0\rangle < \langle\bfu,
\bfx_1\rangle < \cdots < \langle\bfu, \bfx_N\rangle = 1,
\end{equation}
where we have set $\bfx_N  = \bfe_0$.
 
By assumption, the distances between the points $\langle \bfu, \bfx_k \rangle$ take $d{+}1$ values, and we code them as follows:
Let $\bfv = (v_0,v_1,\dots,v_d) \in \bbR_+^{d+1}$ be the vector of distances and let $w = w_1 \cdots w_N \in \{0,1,\dots,d\}^N$ be the finite word coding the distances, defined by
\[
\langle \bfu, \bfx_k \rangle - \langle \bfu ,\bfx_{n-1}\rangle = v_{w_k} = \langle \bfv, \bfe_{w_k} \rangle \qquad (1 \le k \le N);
\]
see Example~\ref{ex:coding} below.
We also define the points $\bfy_k := \bfl(w_1\cdots w_k)$ for $0 \le k \le N$.
Then one has $\langle \bfv, \bfy_k\rangle = \langle \bfu, \bfx_k\rangle$ and, in particular, $\langle \bfv, \bfl(w)\rangle = \langle \bfv, \bfy_N\rangle = \langle \bfu, \bfx_N\rangle = 1$.
We will see that the $\bfy_k$ can be considered as dual of the~$\bfx_k$.
 
Geometrically, the faces $[\bfx_k,0]$, $0 \le n < N$, are in the discrete hyperplane~$\Gamma(\bfu)$ (see~\eqref{eq:discplane}), and the points~$\bfy_k$ form a broken line from the origin to~$\bfl(w)$.
Consider the matrix $\bfM \in \bbZ^{(d+1)\times(d+1)}$ with $(w_k{+}1)$st column being $\bfx_k {-} \bfx_{k-1}$, i.e., $\bfM\, \bfe_{w_k} = \bfx_k {-} \bfx_{k-1}$. 
It satisfies
\[
\transp{\bfM}\, \bfu = \bfv \quad \mbox{and} \quad  \bfM\, \bfy_k = \bfx_k \qquad (0\leq k \leq N)
\]
since $\langle \transp{\bfM} \bfu, \bfe_{w_k}\rangle \,{=}\, \langle \bfu, \bfM \bfe_{w_k}\rangle \,{=}\, \langle  \bfu, \bfx_k{-}\bfx_{k-1} \rangle \,{=}\, \langle \bfv, \bfe_{w_k}\rangle$ and $\bfM (\bfy_k {-} \bfy_{k-1}) \,{=}\, \bfM \bfe_{w_k} \,{=}\,  \bfx_k {-} \bfx_{k-1}$. 
 
If moreover $\bfM^{-1} \in \bbN^{(d+1)\times(d+1)}$, then we can define a substitution $\sigma$ with incidence matrix $M _{\sigma} = \bfM^{-1}$.
We can choose $\sigma(0) = w_N \cdots w_1$ because $\bfM^{-1} \bfe_0 = \bfM^{-1} \bfx_N = \bfy_N = \bfl(w)$.
Then the definition of dual substitutions gives that $\EOSS(U)$ contains all faces $[\bfx,0]$, $\bfx \in \bfS$.
For transposed Brun substitutions~$\sigma$, we will see that all faces in $\EOSS(U)$ are of the form $[\bfx,i]$, $\bfx \in \bfS$, $i \in \calA$, and we can use known results on dual substitutions to get geometric information on the set of points~$\bfS$.

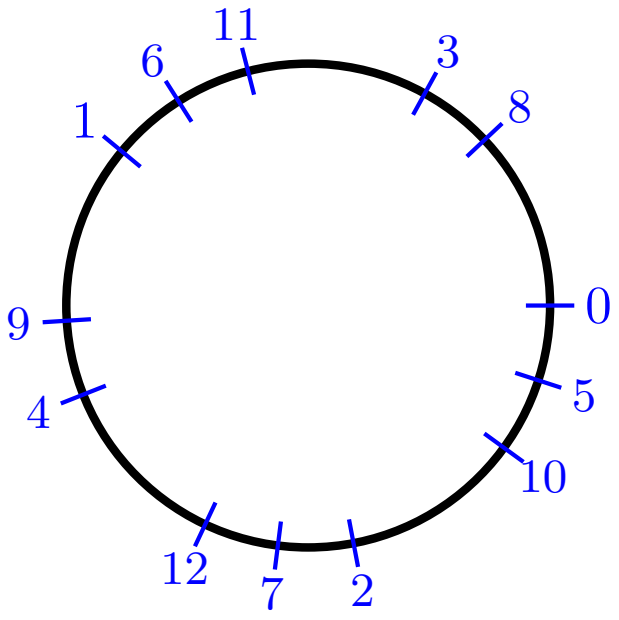
\begin{figure}[ht]
\centering
\begin{tikzpicture}[scale=0.8]
\draw[ultra thick] (0,0) circle(2cm);
\foreach \angle in {2,...,12}
    \draw[thick, blue] (\angle*140.4:1.8cm) -- (\angle*140.4:2.2cm);
\foreach \angle in {2,...,12}
    \node[blue] at (\angle*140.4:2.4) {\small{$\angle$}};
    \node[blue] at (0:2.4) {$0$};
\draw[thick, blue] (0:1.8cm) -- (0:2.2cm);
\node[blue] at (140.4:2.4) {$1$};
 \draw[thick, blue] (140.4:1.8cm) -- (140.4:2.2cm);
 \end{tikzpicture}
\caption{The first $N = 13$ points $n \alpha \bmod 1$ for $\alpha \approx 0.39$.} \label{fig:coding2d}
 \end{figure}

\begin{example} \label{ex:coding}
For $\alpha \approx 0.39$ and $N = 13$, we place the points $0, \alpha, \dots, (N{-}1) \alpha$ on the torus; see Figure \ref{fig:coding2d}.
There are two distances, the distance vector is $\bfv = \transp{\!(8\alpha{-}3, 2{-}5\alpha)}$ (or $\bfv = \transp\!{(2{-}5\alpha, 8\alpha{-}3)}$), and the matrix $\bfM = \big(\!\begin{smallmatrix}-3&2 \\ 8& -5\end{smallmatrix}\!\big)$ satisfies $\transp{\bfM} \binom{1}{\alpha} = \bfv$.
The consecutive distances are coded by the word $w = 0101101011011$.
Since $\bfM^{-1} = \big(\!\begin{smallmatrix}5&2 \\ 8& 3\end{smallmatrix}\!\big)$, there exists a substitution~$\sigma$ such that $M_\sigma = \bfM^{-1}$ and $\sigma(0) = 1101101011010$ (the reversal of~$w$).
For the construction of $\sigma$ in Section~\ref{subsec:ex:CF} below, we have $\sigma(1) = 11010$.
\end{example}

\subsection{Proof of Theorem~\ref{t:SN}} \label{subsec:PT}
In order to prove Theorem~\ref{t:SN}, we construct, for a given vector~$\bfalpha$, sets~$\calS$ with $d{+}1$ differences, by using matrices~$\bfM$ and words~$w$ defined by the Brun algorithm, and we study properties of these sets~$\calS$. We produce arbitrarily long words~$w$ by applying substitutions iteratively, and in a dual way, large subsets of the discrete hyperplane with normal vector $(1,\bfalpha)$.

Let $\bfalpha= (\alpha_1, \dots, \alpha_d)$ be a totally irrational vector in~$\bbR^d$.
Since adding integer vectors and permuting the coordinates do not change the structure of sets of the form  $\{\langle \bfalpha, \bfx \rangle : \bfx \in \calS\}$, $\calS \subset \bbZ^d$, in~$\bbT$, we assume that $1 > \alpha_1 > \alpha_2 > \cdots > \alpha_d > 0$. Let us apply Brun's algorithm to $\bfu = \transp{\!(1,\bfalpha)} \in \bbR_+^{d+1}$. 
Let $(i_n)_{n\in\bbN}$ be the Brun expansion of~$\bfu$, and consider the sequence of transposed Brun substitions $(\transp{\!\beta_{i_n}})_{n\in\bbN}$, as defined in Section~\ref{sec:choice}, with incidence matrices $(\transp{\!B_{i_n}})_{n\in\bbN}$.
Recall that $\bfu^{(n+1)} = (B_{i_0} \cdots B_{i_n})^{-1} \bfu \in \bbR_+^{d+1}$ by \eqref{e:Bu}.

Let $m \in \bbN$, $\sigma = \transp{\!\beta_{i_m}} \circ \cdots \circ \transp{\!\beta_{i_0}}$, and write $\sigma(0) = w_N w_{N-1} \cdots w_1 \in \{0,1,\dots,d\}^N$.
The incidence matrix of~$\sigma$ is $M_\sigma = \transp{\!(B_{i_0} B_{i_1} \cdots B_{i_m})}$.
Let $\bfy_k = \bfl(w_1\cdots w_k)$ for $0 \le k \le N$ and $\bfx_k = M_\sigma^{-1} \bfy_k$.
Then
\[
\langle \bfu, \bfx_k - \bfx_{k-1}\rangle = \langle \bfu, M_\sigma^{-1} (\bfy_k - \bfy_{k-1})\rangle = \langle \transp{\!M}_\sigma^{-1} \bfu, \bfe_{w_k}\rangle = \langle \bfu^{(m+1)}, \bfe_{w_k}\rangle
\]
and thus 
\[
0 = \langle\bfu, \mathbf{0}\rangle = \langle\bfu, \bfx_0\rangle < \langle\bfu,
\bfx_1\rangle < \cdots < \langle\bfu, \bfx_N\rangle = \langle\bfu, \bfe_0\rangle = 1.
\]
Therefore, we have at most $d{+}1$ distances, and the distances are coordinates of~$\bfu^{(m+1)}$; see also Section~\ref{sec:case}.
Since $M_\sigma$ is  unimodular, we have $\bfx_k \in \bbZ^{d+1}$. 
Moreover we deduce from the definition of~$E_1^*$ that 
\begin{equation}
\{\bfx_k:\, 0 \le k < N\} = \{\mathbf{y}:\, [\mathbf{y},0] \in E_1^*(\sigma)(U)\}. \label{e:E1star}
\end{equation}
In other words, the set of points $\{\langle\bfalpha, \pi_d(\bfy)\rangle \bmod 1 : [\mathbf{y},0] \in E_1^*(\sigma)(U)\}$ partitions the torus $\bbR/\bbZ$ into intervals having at most $d{+}1$ lengths (and even exactly $d{+}1$ lengths for sufficiently large~$m$ since the entries of  $\bfu$ are rationally independent), with $\pi_d$ defined in~\eqref{eq:pid}.

Let
\[
\calS_m = \{\pi_d(\bfx) \,:\, [\bfx,0] \in \EOS(\tBrun_{i_m} \circ \cdots \circ \tBrun_{i_0})(U)\} \subset \bbZ^d.
\]
Then $\calS_m$ is 2-connected by Proposition~\ref{p:connected}. 

For $d=2$, we know from \cite[Theorem~5.4~(1)]{BBJS14} that $\calS_m$ contains arbitrarily large balls provided that the Brun expansion $(i_n)_n$ contains infinitely many~$2$s, which is the case for all totally irrational~$\bfalpha$ by \cite{Bru58}.

\begin{remark}\label{rem:algebraic}
We are not able to prove in higher dimension that, for a.e.~$\bfalpha$, the sets~$\calS_m$ contain arbitrarily large balls when $m$ tends to infinity, even for dimensions where the Brun algorithm converges strongly. However,
when $\bfalpha$ has a  periodic  Brun expansion (which implies in particular that $\bfalpha$ has algebraic entries), 
then the sets~$\calS_m$ contain arbitrarily large balls when $m$ tends to infinity by Lemma~\ref{l:BrunPDS}.
\end{remark}

\subsection{1-dimensional rotation and continued fractions} \label{subsec:ex:CF}

Let us consider the  points $n \alpha \bmod 1$, $0 \le n < N$, for a given irrational real number~$\alpha$ and $N \geq 1$.
We recall that there are two distances if and only if $N = (r{+}1) q_k + q_{k-1} $, with $0 \leq r < a_{k+1}$; see Figure~\ref{fig:coding2d} for a representation on the unit circle. 
This can be conveniently expressed in terms of Farey points.
A~$Q$-Farey point is a rational point of the form $p/q$ with $0 \leq p/q \leq 1$, $\gcd(p,q)=1$, $ 1 \leq q \le Q$.

Let $p/q$ and $p'/q'$ be two successive $(q{+}q'{-}1)$-Farey points such that $p / q < \alpha < p'/q'$.
When $N = q+q'$, there are $q'$ intervals  of  length  $q \alpha - p = q\alpha - \lfloor q \alpha\rfloor$ and $q$ intervals of length $p' - q' \alpha = 1 - (q' \alpha {-} \lfloor q' \alpha\rfloor)$.
(The closest points to $0$ are $q \alpha {-} p$ and  $p' {-} q' \alpha$.)
One checks that   
\[
q'  (q \alpha - p)  +  q ( p'-q' \alpha) =1.
\]

Let $\alpha  = [0; a_1, a_2, \dots ]$ with sequence of partial quotients $(a_k)_{k \geq 1}$ and sequence of  convergents $(p_k/q_k)_{k \geq 0}$.
If $N = (r{+}1)q_k  + q_{k-1}$, with $0 \leq r < a_{k+1}$, then the points $\frac{p_k}{q_k}$ and $\frac{r p_k+p_{k-1}}{r q_k+q_{k-1}}$ are consecutive $((r{+}1) q_k {+} q_{k-1}{-}1)$-Farey points, and the lengths of the intervals are $(-1)^k (\alpha q_k {-} p_k)$ and $(-1)^k (p_{k-1} {-} \alpha q_{k-1} ) - r (-1)^k (\alpha q_k {-} p_k) = (-1)^k (r p_k {+} p_{k-1} - \alpha (r q_k {+} q_{k-1}))$.

We apply the Brun algorithm (with $d=1$, which corresponds to the ordered form of the usual additive version of the Euclidean algorithm) to the vector $\transp{\!(1,\alpha)}$. 
We recall that the (transposed) Brun substitutions for $d=1$ are Sturmian substitutions; see e.g.\ \cite{Berstel&Seebold:2002}.

For the irrational number $\alpha  = [0; a_1, a_2, \dots ]$, define the sequence of substitutions
\[
(\sigma_0,\sigma_1,\dots) := ( \underbrace{\tBrun_0,\dots,\tBrun_0}_{a_1{-}1\ \text{times}}, \tBrun_1, \underbrace{\transp{\!}\tilde{\beta}_0,\dots,\transp{\!}\tilde{\beta}_0}_{a_2{-}1\ \text{times}}, \transp{\!}\tilde{\beta}_1,  \underbrace{\tBrun_0,\dots,\tBrun_0}_{a_3{-}1\ \text{times}}, \tBrun_1, \underbrace{\transp{\!}\tilde{\beta}_0,\dots,\transp{\!}\tilde{\beta}_0}_{a_4{-}1\ \text{times}}, \transp{\!}\tilde{\beta}_1, \dots),
\]
with
\[  
\tBrun_0:\, \left\{\begin{aligned}0&\mapsto 01,\\ 1&\mapsto 1.\end{aligned}\right. \quad
\tBrun_1:\, \left\{\begin{aligned}0&\mapsto 10,\\ 1&\mapsto 0,\end{aligned}\right. \quad
\transp{\!}\tilde{\beta}_0:\ \left\{\begin{aligned}
0 & \mapsto 10, \\ 1 & \mapsto 1,  \end{aligned}\right. \qquad
\transp{\!}\tilde{\beta}_1:\ \left\{\begin{aligned}
0 & \mapsto 01, \\ 1 & \mapsto 0.
\end{aligned}\right.
\]
Let 
\[
m = \sum_{i=1}^k a_i + r\ \mbox{with}\ 0 \le r < a_{k+1}, \qquad N = (r{+}1) q_k + q_{k-1},
\]
and consider the substitution $\sigma = \sigma_{m-1} \circ \dots \circ \sigma_1 \circ \sigma_0$.
Then
\[
\begin{aligned}
M_{\sigma} & = \transp{\!B}_0^r\, \transp{\!B}_1\, \transp{\!B}_0^{a_k-1}\, \transp{\!B}_1\, \transp{\!B}_0^{a_{k-1}-1} \cdots \transp{\!B}_1\, \transp{\!B}_0^{a_1-1} \\
& = \begin{pmatrix} 1 & 0 \\ r & 1 \end{pmatrix} \begin{pmatrix} a_k & 1 \\ 1 & 0 \end{pmatrix} \begin{pmatrix} a_{k-1} & 1 \\ 1 & 0 \end{pmatrix} \cdots \begin{pmatrix} a_1 & 1 \\ 1 & 0 \end{pmatrix} \\
& = \begin{pmatrix} 1 & 0 \\ r & 1 \end{pmatrix} \begin{pmatrix} q_{k} & p_{k} \\ q_{k-1} & p_{k-1} \end{pmatrix} = \begin{pmatrix} q_k & p_k \\ rq_{k} + q_{k-1} & rp_{k} + p_{k-1} \end{pmatrix}.
\end{aligned}
\]
Since 
\[
M_\sigma^{-1} = (-1)^k \begin{pmatrix} rp_{k} + p_{k-1} & -p_k \\ - rq_{k} - q_{k-1}  & q_k \end{pmatrix},
\]
we have, for $\bfu = \transp{\!(1, \alpha)}$,
\[
\begin{aligned}
\langle \bfu, M_{\sigma}^{-1}  \mathbf{e}_0 \rangle  &=  (-1)^k \big(r p_k {+} p_{k-1} - \alpha(r q_k {+} q_{k-1})\big), \\
\langle \bfu, M_{\sigma}^{-1} \mathbf{e}_1 \rangle &= (-1)^k (\alpha q_k - p_k).
\end{aligned}
\]
Then $|\sigma(0)| = N$ and we obtain that
\[
\{\pi_1(\bfx) : [\bfx,0] \in \EOSS(U)\} = \{0,1,\dots,N{-}1\},
\]
i.e., (the reversal) of $\sigma(0)$ is a coding of the distances of the set $\{n \alpha : 0 \le n < N\} \bmod 1$.

We recover the link developed in \cite{Ravenstein:1988,Siegel:2001} between Sturmian words and codings of the  distances for 
Kronecker sequences $(n \alpha)_n$. In the two distance case, the coding words are generated by Sturmian substitutions, and are thus Sturmian words.

\begin{example}
We continue Example~\ref{ex:coding}.
Let $\alpha \approx 0.39 = [0;2,1,1,3,\dots]$.
For $m=5=a_1+a_2+a_3+r$, with $r=1$, we have $\sigma = \transp{\!}\tilde{\beta}_0 \circ \tBrun_1 \circ \transp{\!}\tilde{\beta}_1 \circ \tBrun_1 \circ \tBrun_0$ and $M_\sigma = \big(\!\begin{smallmatrix}q_3 & p_3 \\ q_3 + q_2 & p_3 + p_2 \end{smallmatrix}\!\big) = \big(\!\begin{smallmatrix}5 & 2 \\ 8  & 3 \end{smallmatrix}\!\big)$, $\sigma(0) = 1101101011010$, $|\sigma(0)| = N = 13$. 
The reversed word $0101101011011$ codes the distances of $\{n\alpha : 0 \le n < N\}$ in~$\bbT$; see Figure~\ref{fig:coding2d}.
Note that this holds for all $\alpha$ with continued fraction expansion $[0;2,1,1,a_4,a_5,\dots]$ such that $a_4 \ge 2$, i.e., $\frac{5}{13} < \alpha < \frac{2}{5}$. 

As another example, consider $\alpha \approx 0.38 = [0;2,1,1,1,\dots]$ and $m=5=a_1+a_2+a_3+a_4$.
Then we have $\sigma = \transp{\!}\tilde{\beta}_1 \circ \tBrun_1 \circ \transp{\!}\tilde{\beta}_1 \circ \tBrun_1 \circ \tBrun_0$ and $M_\sigma = \big(\!\begin{smallmatrix}q_4 & p_4 \\ q_3 & p_3 \end{smallmatrix}\!\big) = \big(\!\begin{smallmatrix}8 & 3 \\ 5  & 2 \end{smallmatrix}\!\big)$, $\sigma(0) = 0010010100101$, $|\sigma(0)| = N = 13$. 
Now, the distances of $\{n\alpha : 0 \le n < N\}$ in~$\bbT$ are coded by $1010010100100$, which is the same word as in the previous paragraph up to permutation of letters. 
This holds for all $\alpha = [0;2,1,1,1,a_5,a_6,\dots]$, i.e., $\frac{3}{8} < \alpha < \frac{5}{13}$.

The distances are $8\alpha{-}3$ and $2{-}5\alpha$ in both cases, i.e., for all $\alpha$ between the consecutive $12$-Farey points $3/8$ and~$2/5$.
The letter $0$ represents the larger of the two distances, which is $8\alpha{-}3$ if $\alpha > 5/13$ and $2{-}5\alpha$ if $\alpha < 5/13$, the letter $1$ the smaller one.
\end{example}

\section{Triangulations of the torus by Kronecker sequences}\label{sec:dual}
We now consider a generalization of the three distance theorem for sets of points in~$\bbT^d$ of the form $\{\mathbf{0}, \bfalpha, \dots, (N{-}1) \bfalpha\}$ modulo~$1$, with $\bfalpha \in \bbR^d$ assumed to be totally irrational.
We recall that there exist two main types of such generalizations,  either considering mutual distances between these points or considering these points as vertices of triangulations.
We develop the second viewpoint.

Chevallier proved in~\cite{Chevallier:2014} that there exists a Kronecker triangulation~$\calT_N$ of~$\bbR^2$ (invariant under $\bbZ^2$-translations) with set of vertices $\{\mathbf{0}, \bfalpha, \dots, (N{-}1) \bfalpha\} + \bbZ^2$ and at most 10 triangles up to translation; see also \cite{Chevallier:96}. Moreover, the maximum of diameters of triangles of~$\calT_N$ tends to zero as $N$ tends to infinity.
We replace triangles by compact sets, which are the closures of their interiors and have fractal boundaries of measure zero, more precisely by Rauzy fractals.
We show that, for $d\in\{2,3\}$ and almost all $\bfalpha \in \bbR^d$,  there exists a Kronecker tessellation of~$\bbT^d$ by at most $2d{+}2$ pieces:
we can tile~$\bbR^d$ with at most $2d{+}2$ compact sets up to translation such that the set of control points is $\{\mathbf{0},\bfalpha,\dots, (N{-}1)\bfalpha\} + \bbZ^d$; moreover, their diameter tends to~$0$ with~$N$. The price to pay for such a low number of pieces is that they have fractal boundary. To this end, we use the Brun algorithm, now with Brun substitutions. This approach is thus dual (in terms of substitutions) to the one developed in Section~\ref{sec:LFproofs}; we use the Brun algorithm to approximate a line given by~$\bfalpha$ instead of a hyperplane.  We now require  strong convergence properties of the Brun algorithm; this is why our results are restricted to $d \in \{2,3\}$.
In the following proposition, we consider only $\bfalpha = (\alpha_1,\dots,\alpha_d) \in \bbR_+^d$ with $1{-}\|\bfalpha\|_1 > \alpha_1 > \cdots > \alpha_d > 0$ because of the following remark. 
We recall that all partitions are understood to be up to sets of measure zero.

\begin{remark}\label{rem:order} 
Let $\bfalpha \in \bbR^d$ be a totally irrational vector. 
The structure of sets of the form $\{n \bfalpha : 0\le n < N\}$ in~$\bbT^d$ does not change if we apply a map in $\mathrm{GL}(d,\bbZ)$ to~$\bfalpha$.
In particular, we can assume, w.l.o.g., that $\bfalpha \in (0,1/2)^{d}$ and that $\alpha_1 > \alpha_2 > \cdots > \alpha_d$ because be can add integers, change the sign and take permutations of coordinates.
Since maps of the form $\bfalpha \mapsto (\alpha_1{-}\alpha_2{-}\cdots{-}\alpha_d,\dots,\alpha_{d-1}{-}\alpha_d,\alpha_d)$ are in $\mathrm{GL}(d,\bbZ)$, we can also assume that $\|\bfalpha\|_1 < 1/2$. 
\end{remark}

\begin{proposition}\label{prop:tilingBrun}
Let $\bfalpha = (\alpha_1,\dots,\alpha_d) \in \bbR_+^d$ with $1{-}\|\bfalpha\|_1 > \alpha_1 > \cdots > \alpha_d > 0$.
Let $(\sigma_n)_{n\ge0}$ be the sequence of Brun substitutions associated with the vector $\bfu = \transp{\!(1{-}\|\bfalpha\|_1,\alpha_1,\dots,\alpha_d)}$.
Assume that the Rauzy fractals~$\calR(i)$ are compact, that $\bigcup_{i\in\calA} \pi_d(\calR(i))$ forms a partition of~$\bbT^d$ and that the union in the set equation~\eqref{e:setequation0} is disjoint for all $m \ge 1$, $i \in \calA$.
Then, for each $N \ge 2$, the set of points $\{n\bfalpha : 0\le n < N\}$ provides the partition
\begin{equation} \label{e:partitionN}
\bbT^d = \bigcup_{0\le n<N} \big(n\bfalpha + \calT_N(n)\big),
\end{equation}
where the tiles $\calT_N(n)$ are given, for $|\sigma_{[0,m-1)}(01)| < N \le |\sigma_{[0,m)}(01)|$, $m \ge 1$, by
\begin{equation} \label{eq:tilesT}
\calT_N(n) := \left\{\begin{array}{ll} \hspace{-.25em} \bigcup_{i\in\calA:\,|\sigma_{[0,m)}(i)|>n} \pi_d(\calR^{(m)}(i)) & \mbox{if}\ N \le n + h|\sigma_{[0,m)}(1)| <  |\sigma_{[0,m)}(01)|,\, h\ge 1, \hspace{-1.25em}\\[1ex] \hspace{-.25em} \bigcup_{i\in\calA:\,|\sigma_{[0,m+1)}(i)|>n} \pi_d(\calR^{(m+1)}(i)) \hspace{-.5em} & \mbox{otherwise}. \end{array}  \right.
\end{equation}

Moreover, the collection $\{\calT_N(n) : 0 \le n < N\}$ has at most $2d{+}2$ elements.
\end{proposition}

\begin{proof}
To show that \eqref{e:partitionN} is a partition, consider first $N = |\sigma_{[0,m)}(01)|$, $m \ge 0$.
Then $\calT_N(n) = \bigcup_{j\in\calA:\, |\sigma_{[0,m+1)}(j)|>n} \pi_d(\calR^{(m+1)}(j))$ for all $0 \le n < N$ by the definition~\eqref{eq:tilesT}.
By assumption, we have the partitions
\[
\bbT^d = \bigcup_{i\in\calA} \pi_d(\calR(i)) \quad \mbox{and} \quad
\calR(i) = \hspace{-2em} \bigcup_{\substack{p\in\calA^*,\,j\in\calA:\\pi\,\text{is a prefix of}\ \sigma_{[0,m+1)}(j)}} \hspace{-2em} \big(|p|\bfu - \bfl(p) + \calR^{(m+1)}(j)\big) \quad \mbox{for all}\ i \in \calA.
\]
This implies that 
\[
\begin{aligned}
\bbT^d & = \bigcup_{j\in\calA} \bigcup_{0\le n<|\sigma_{[0,m+1)}(j)|} \big(n\bfalpha + \pi_d(\calR^{(m+1)}(j))\big) \\
& = \bigcup_{0\le n<|\sigma_{[0,m)}(01)|} \bigg(n\bfalpha + \bigcup_{j\in\calA:\, |\sigma_{[0,m+1)}(j)|>n} \pi_d(\calR^{(m+1)}(j))\bigg) \\
& = \bigcup_{0\le n<|\sigma_{[0,m)}(01)|} \big(n\bfalpha + \calT_{|\sigma_{[0,m)}(01)|}(n)\big)
\end{aligned}
\]
are partitions, hence \eqref{e:partitionN} is a partition for $N = |\sigma_{[0,m)}(01)|$. 

Let now $|\sigma_{[0,m-1)}(01)| < N < |\sigma_{[0,m)}(01)|$, $n \ge 1$, and compare $\calT_N(n)$ with~$\calT_{N+1}(n)$.
We have $\calT_N(n) = \calT_{N+1}(n)$ for all $0 \le n < N$, except when $n = N{-}h|\sigma_{[0,m)}(1)|$, $h \ge 1$.
Therefore, \eqref{e:partitionN} is a partition when $\bbT^d = \bigcup_{0\le n< N{+}1} \big(n\bfalpha + \calT_{N+1}(n)\big)$ is a partition and
\begin{equation} \label{e:NN1}
\begin{aligned}
& \bigcup_{1 \le h \le \lfloor N/|\sigma_{[0,m)}(1)|\rfloor} \hspace{-2em} \big((N{-}h|\sigma_{[0,m)}(1)|)\bfalpha + \calT_N(N{-}h|\sigma_{[0,m)}(1)|)\big) \\
& \quad = \big(N\bfalpha + \calT_{N+1}(N)\big) \cup \hspace{-2em} \bigcup_{1 \le h \le \lfloor N/|\sigma_{[0,m)}(1)|\rfloor} \hspace{-2em} \big((N{-}h|\sigma_{[0,m)}(1)|)\bfalpha + \calT_{N+1}(N{-}h|\sigma_{[0,m)}(1)|)\big)
\end{aligned}
\end{equation}
holds with disjoint unions.
The first union in \eqref{e:NN1} is disjoint because, for $N' = |\sigma_{[0,m-1)}(01)|$, we have $\calT_N(N{-}h|\sigma_{[0,m)}(1)|) = \calT_{N'}(N{-}h|\sigma_{[0,m)}(1)|)$ and $\bbT^d = \bigcup_{0\le n< N'} \big(n\bfalpha + \calT_{N'}(n)\big)$ is a partition of~$\bbT^d$ by the previous paragraph.
The second union is contained in $\bigcup_{0\le n< N{+}1} \big(n\bfalpha + \calT_{N+1}(n)\big)$.
Since \eqref{e:partitionN} is a partition for $N = |\sigma_{[0,m)}(01)|$, we get that \eqref{e:partitionN} is a partition for $N = |\sigma_{[0,m)}(01)| {-} 1$ if \eqref{e:NN1} holds for this~$N$, and, recursively, \eqref{e:partitionN} is a partition for all $|\sigma_{[0,m-1)}(01)| < N < |\sigma_{[0,m)}(01)|$ if \eqref{e:NN1} holds for all $|\sigma_{[0,m-1)}(01)| < N < |\sigma_{[0,m)}(01)|$.

In order to prove \eqref{e:NN1} for $|\sigma_{[0,m-1)}(01)| < N < |\sigma_{[0,m)}(01)|$, note that
\begin{align}
\calT_N(N{-}h|\sigma_{[0,m)}(1)|) & = \bigcup_{i\in\calA:\,h|\sigma_{[0,m)}(1)|+|\sigma_{[0,m)}(i)|>N} \pi_d(\calR^{(m)}(i)), \label{e:TNh} \\
\calT_{N+1}(N{-}h|\sigma_{[0,m)}(1)|) & = \bigcup_{j\in\calA:\,h|\sigma_{[0,m)}(1)|+|\sigma_{[0,m+1)}(j)|>N} \pi_d(\calR^{(m+1)}(j)), \label{e:TNh2}
\end{align} 
for $h \ge 1$, and
\[
\calT_{N+1}(N) = \hspace{-2em} \bigcup_{j\in\calA:\,|\sigma_{[0,m+1)}(j)|>N} \hspace{-2em} \pi_d(\calR^{(m+1)}(j)) = \pi_d(\calR^{(m+1)}(j')), \quad \mbox{with}\ j' \in \calA\ \mbox{such that}\ \sigma_m(j') = 10;
\]
the equations for $\calT_{N+1}(N)$ follow from the definition~\eqref{eq:tilesT},
\[
|\sigma_{[0,m)}(0)| \le \max_{i\in\calA} |\sigma_{[0,m)}(i)| = |\sigma_{[0,m-1)}(01)|< N < |\sigma_{[0,m)}(01)|,
\]
and $\sigma_{[0,m+1)}(j) = \sigma_{[0,m)}(i)$ for some $i \in \calA$ if $j \in \calA \setminus \{j'\}$.
(The equation $\max_{i\in\calA} |\sigma_{[0,m)}(i)| = |\sigma_{[0,m-1)}(01)|$ can be easily shown for sequences of Brun substitutions by induction on~$n$.)
To compare Rauzy subtiles of the form $\calR^{(m)}(i)$ and~$\calR^{(m+1)}(j)$, we use that
\[
\calR^{(m)}(i) = \bigcup_{\substack{p\in\calA^*,\,j\in\calA:\\pi\,\text{is a prefix of}\ \sigma_m(j)}} \Big(\big|\sigma_{[0,m)}(p)\big|\bfu - \bfl\big(\sigma_{[0,m)]}(p)\big) + \calR^{(m+1)}(j)\Big),
\]
which is the special case of \eqref{e:setequation} for $n = m{+}1$.
By the form of the Brun substitutions, $p$ can only be the empty word or the letter~$1$.
Each letter $i \ge 2$ is the image of a unique letter~$j$, $i=1$ occurs only in $\sigma_m(j') = 10$, and $i = 0$ occurs as $\sigma_m(j) = 0$ and in $\sigma_m(j') = 10$.  
This implies that
\[
\calR^{(m)}(i) \,{=} \begin{cases}
\!\calR^{(m+1)}(j) & \mbox{if}\ i \ge 2, \sigma_m(j) = i, \\ 
\!\calR^{(m+1)}(j') & \mbox{if}\ i = 1, \sigma_m(j') = 10, \\
\!\calR^{(m+1)}(j) \,{\cup}\, \big(|\sigma_{[0,m)}(1)| \bfu {-} \bfl(\sigma_{[0,m)}(1)) {+} \calR^{(m+1)}(j')\big) \hspace{-.5em} & 
\mbox{if}\ i = 0, \sigma_m(j) =0, \sigma_m(j') = 10.
\end{cases}
\]
Since $\sigma_{[0,m+1)}(j) = \sigma_{[0,m)}(i)$ when $\sigma_m(j) = i$ and  $|\sigma_{[0,m)}(01)| > N$, we have thus
\[
\begin{aligned}
\bigcup_{i\in\calA:\,h|\sigma_{[0,m)}(1)|+|\sigma_{[0,m)}(i)|>N} \hspace{-4em} \calR^{(m)}(i)\, & = \big(|\sigma_{[0,m)}(1)|\bfu -  \bfl(\sigma_{[0,m)}(1) + \calR^{(m+1)}(j')\big) \\
& \hspace{-5em} \cup \begin{cases}\bigcup_{j\in\calA:\,h|\sigma_{[0,m)}(1)|+|\sigma_{[0,m+1)}(j)|>N} \calR^{(m+1)}(j) & \mbox{if}\, (h{+}1)|\sigma_{[0,m)}(1)| > N, \\ \bigcup_{j\in\calA\setminus\{j'\}:\,h|\sigma_{[0,m)}(1)|+|\sigma_{[0,m+1)}(j)|>N} \calR^{(m+1)}(j) \hspace{-.75em} & \,\mbox{otherwise,}\end{cases}
\end{aligned}
\]
for all $h \ge 1$.
Note that $(h{+}1) |\sigma_{[0,m)}(1)| > N$ for $h = \lfloor N/|\sigma_{[0,m)}(1)|\rfloor$, and $(h{+}1) |\sigma_{[0,m)}(1)| \le N$ for smaller~$h$.
Applying $\pi_d$ and using \eqref{e:TNh} and \eqref{e:TNh2}, we obtain that
\[
\begin{aligned}
& \bigcup_{1 \le h \le \lfloor N/|\sigma_{[0,m)}(1)|\rfloor}
\big((N{-}h|\sigma_{[0,m)}(1)|\bfalpha) + \calT_N(N{-}h|\sigma_{[0,m)}(1)|)\big) \\
& = \bigcup_{1 \le h \le \lfloor N/|\sigma_{[0,m)}(1)|\rfloor} \bigcup_{j\in\calA\setminus\{j'\}:\,h|\sigma_{[0,m)}(1)|+|\sigma_{[0,m+1)}(j)|>N} \hspace{-5em} \big((N{-}h|\sigma_{[0,m)}(1)|\bfalpha) + \pi_d(\calR^{(m+1)}(j)\big) \\
& \quad \cup \bigcup_{0 \le h \le \lfloor N/|\sigma_{[0,m)}(1)|\rfloor} \hspace{-2em}  \big((N{-}h|\sigma_{[0,m)}(1)|)\bfalpha + \pi_d( \calR^{(m+1)}(j'))\big) \\
& = \big(N\bfalpha + \calT_{N+1}(N)\big) \cup \hspace{-3em} \bigcup_{1 \le h \le \lfloor N/|\sigma_{[0,m)}(1)|\rfloor} \hspace{-3em} \big((N{-}h|\sigma_{[0,m)}(1)|\bfalpha) + \calT_{N+1}(N{-}h|\sigma_{[0,m)}(1)|)\big),
\end{aligned}
\]
i.e., \eqref{e:NN1} holds.
Therefore, \eqref{e:partitionN} also holds. 

Since there are are at most $\#\calA = d{+}1$ different subsets of the form $\{i\in\calA:|\sigma_{[0,m)}(i)|>n\}$ for all~$m$, the number of different pieces~$\calT_N(n)$, $0 \le n < N$, is at most~$2d{+}2$.
\end{proof}

We can now prove Theorem~\ref{theo:triangulation} and show that our construction sometimes gives $2d{+}2$ different pieces.

\begin{proof}[Proof of Theorem~\ref{theo:triangulation}]
By Remark~\ref{rem:order}, we can assume that $\bfalpha$ satisfies the conditions of Proposition~\ref{prop:tilingBrun}.
By Proposition~\ref{theo:RFBrun}, the assumptions on Rauzy fractals of Proposition~\ref{prop:tilingBrun} hold for $\bfu$ given by almost all such~$\bfalpha$ (in dimension $d =2,3$).
Therefore, Proposition~\ref{prop:tilingBrun} provides a Kronecker tesselation $\bbT^d = \bigcup_{0\le n< N} \big(n\bfalpha + \calT_N(n)\big)$ with at most $2d{+}2$ different pieces~$\calT_N(n)$.
Since, by Proposition~\ref{theo:RFBrun}, each subtile $\calR^{(m)}(i)$ is the closure of its interior, this also holds for~$\calT_N(n)$.
Moreover, as the diameter of~$\calR^{(m)}$ tends to~$0$ as $m\to\infty$, that of~$\calT_N(n)$ tends to~$0$ as $N\to\infty$.
\end{proof}

\begin{remark} \label{r:sharp}
For $d \ge 2$, the number of $2d{+}2$ different pieces in Proposition~\ref{prop:tilingBrun} is attained for certain sequences of substitutions and numbers~$N$: 
Let $\sigma_{2n} = \beta_d$ and $\sigma_{2n+1} = \beta_0$ for all $n \ge 0$, and $N = 3\,2^d$.
We have $(\beta_0 \circ \beta_d)^d(i) = (\beta_0 \circ \beta_d)^{i-1}(0)$ for $1 \le i \le d$, $|(\beta_0 \circ \beta_d)^i(0)|_j = 2^{i-j}$ for $0 \le j \le i \le d$, thus $|\sigma_{[0,2d+1)}(0)| = |\beta_d \circ (\beta_0 \circ \beta_d)^d(0)| = 3\,2^d - 1$, $|\sigma_{[0,2d+1)}(i)| = 3\,2^{i-1} - 1$ for $1 \le i \le d$, $|\sigma_{[0,2d+2)}(1)| = |\sigma_{[0,2d+1)}(10)| = 3\,2^d + 1$, $|\sigma_{[0,2d+2)}(i)| = |\sigma_{[0,2d+1)}(i)|$ for $i \ne 1$.
This implies that $m = 2d{+}1$ and, since $|\sigma_{[0,2d+1)}(1)| = 2$,
\[
\calT_N(n) = \left\{\begin{array}{ll} \hspace{-.25em} \bigcup_{i\in\calA:\,|\sigma_{[0,2d+1)}(i)|>n} \pi_d(\calR^{(2d+1)}(i)) & \mbox{if $n$ is even}, \\[1ex] \hspace{-.25em} \bigcup_{i\in\calA:\,|\sigma_{[0,2d+2)}(i)|>n} \pi_d(\calR^{(2d+2)}(i)) \hspace{-.5em} & \mbox{if $n$ is odd}, \end{array}  \right. (0 \le n < N).
\]
In particular, we have
\[
\begin{gathered}
\calT_N(0) = \pi_d(\calR^{(2d+1)}),\ \calT_N(1) = \pi_d(\calR^{(2d+2)}),\ \calT_N(3\,2^j{-}2) = \hspace{-1em} \bigcup_{i\in\calA\setminus\{1,\dots,j\}} \hspace{-1em} \pi_d(\calR^{(2d+1)}(i)) \ (1 \le j \le d), \\
\calT_N(3\,2^j{-}1) = \hspace{-1em} \bigcup_{i\in\calA\setminus\{2,\dots,j+1\}} \hspace{-1em} \pi_d(\calR^{(2d+2)}(i)) \ (1 \le j < d), \quad \calT_N(3\,2^d{-}1) = \pi_d(\calR^{(2d+2)}(1)).
\end{gathered}
\]
Since all subtiles have non-empty interior, all pieces $\calT_N(0)$ and $\calT_N(3\,2^j{-}2)$, $1 \le j \le d$, are different, and all pieces $\calT_N(1)$ and $\calT_N(3\,2^j{-}1)$, $1 \le j \le d$, are different.
Since $\calT_N(n) \subseteq \pi_d(\calR^{(2d+2)})$ for odd~$n$, $\calT_N(n) \supseteq \pi_d(\calR^{(2d+1)}(0))$ for even~$n$, and $\calR^{(2d+1)}(0) \not\subseteq \calR^{(2d+2)}$, a piece for even~$n$ cannot be equal to a piece for odd~$n$.
Therefore, we have $2d{+}2$ different pieces.
\end{remark}

\begin{example} \label{ex:brun31}
Let $d=2$, $\sigma_{2n} = \beta_2$, $\sigma_{2n+1} = \beta_0$, for all $n \ge 0$.
Then $|\sigma_{[0,6)}(2)| = |\sigma_{[0,5)}(2)| = |\sigma_{[0,4)}(0)| = 5$, $|\sigma_{[0,4)}(1)| = |\sigma_{[0,3)}(10)| = 6$, $|\sigma_{[0,5)}(1)| = |\sigma_{[0,4)}(2)| = 2$, $|\sigma_{[0,6)}(0)| = |\sigma_{[0,5)}(0)| = |\sigma_{[0,4)}(10)| = 11$, $|\sigma_{[0,6)}(1)| = |\sigma_{[0,5)}(10)| = 13$.
For $N = 6$, we have, by \eqref{eq:tilesT} with $m = 3$,
\[
\calT_6(0) = \calT_6(1) = \pi_2(\calR^{(4)}), \ \calT_6(2) = \calT_6(3) = \calT_6(4) = \pi_2(\calR^{(4)}(0) \cup \calR^{(4)}(1)), \ \calT_6(5) = \pi_2(\calR^{(4)}(1)).
\]
\begin{figure}[ht]
\centerline{\includegraphics{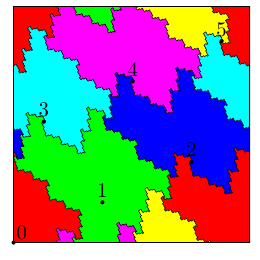} \includegraphics{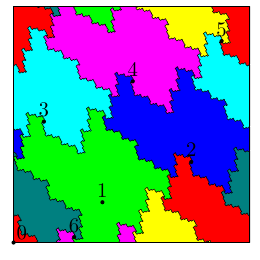} \includegraphics{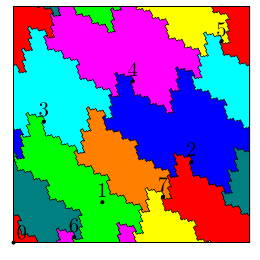}}
\vspace{-2ex}
\centerline{$N = 6$ \hspace{9.5em} $N = 7$ \hspace{9.5em} $N = 8$}

\medskip
\centerline{\includegraphics{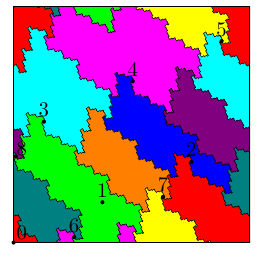} \includegraphics{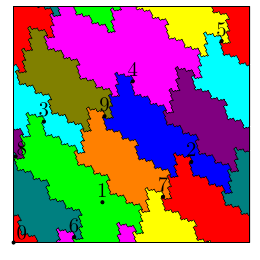} \includegraphics{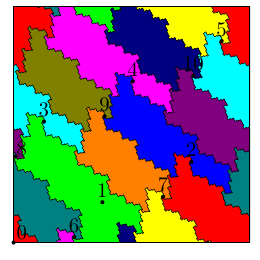}}
\vspace{-2ex}
\centerline{$N = 9$ \hspace{9em} $N = 10$ \hspace{9em} $N = 11$}

\medskip
\centerline{\includegraphics{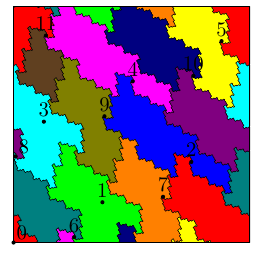} \includegraphics{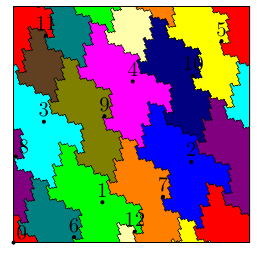}}
\vspace{-2ex}
\centerline{$N = 12$ \hspace{9em} $N = 13$}
\caption{Partitions $\mathbb{T}^2 = \bigcup_{0\le n < N} (n\bfalpha {{+}} \calT_N(n))$, $6 \le N \le 13$, for Example~\ref{ex:brun31}, with $\calT_N(0)$ in~red, $\bfalpha {+} \calT_N(1)$ in green, $2\bfalpha {+} \calT_N(2)$ in blue, $3\bfalpha {+} \calT_N(3)$ in cyan, $4\bfalpha {+} \calT_N(4)$ in magenta, $5\bfalpha {+} \calT_N(5)$ in yellow, $6\bfalpha {+} \calT_N(6)$ in teal, $7\bfalpha {+} \calT_N(7)$ in orange, $8\bfalpha {+} \calT_N(8)$ in purple, $9\bfalpha {+} \calT_N(9)$ in olive, $10\bfalpha {+} \calT_N(10)$ in navy blue, $11\bfalpha {+} \calT_N(11)$ in brown, $12\bfalpha {+} \calT_N(12)$ in cream.}
\end{figure}
For $|\sigma_{[0,3)}(01)| = 6 < N \le 11 = |\sigma_{[0,4)}(01)|$, \eqref{eq:tilesT} with $m = 4$ gives the following $\calT_N(n)$ (where we omit the map~$\pi_2$):
\[
\begin{array}{c|c|c|c|c|c}
\hspace{-.4em}n\!\setminus\!N\hspace{-.4em} & 7 & 8 & 9 & 10 & 11 \\ \hline 
0 & \calR^{(5)} & \calR^{(5)} & \calR^{(5)} & \calR^{(5)} & \calR^{(5)} \\
1 & \calR^{(4)} & \calR^{(5)} & \calR^{(5)} & \calR^{(5)} & \calR^{(5)} \\
2 & \! \calR^{(4)}(0) {\cup} \calR^{(4)}(1) \! & \! \calR^{(4)}(0) {\cup} \calR^{(4)}(1) \! & \! \calR^{(5)}(0) {\cup} \calR^{(5)}(2) \! & \! \calR^{(5)}(0) {\cup} \calR^{(5)}(2) \! & \! \calR^{(5)}(0) {\cup} \calR^{(5)}(2) \\
3 & \! \calR^{(4)}(0) {\cup} \calR^{(4)}(1) \! & \! \calR^{(4)}(0) {\cup} \calR^{(4)}(1) \! & \! \calR^{(4)}(0) {\cup} \calR^{(4)}(1) \! & \! \calR^{(5)}(0) {\cup} \calR^{(5)}(2) \! & \! \calR^{(5)}(0) {\cup} \calR^{(5)}(2) \\
4 & \! \calR^{(4)}(0) {\cup} \calR^{(4)}(1) \! & \! \calR^{(4)}(0) {\cup} \calR^{(4)}(1) \! & \! \calR^{(4)}(0) {\cup} \calR^{(4)}(1) \! & \! \calR^{(4)}(0) {\cup} \calR^{(4)}(1) \! & \! \calR^{(5)}(0) {\cup} \calR^{(5)}(2) \\
5 & \calR^{(5)}(0) & \calR^{(5)}(0) & \calR^{(5)}(0) & \calR^{(5)}(0) & \calR^{(5)}(0) \\
6 & \calR^{(5)}(0) & \calR^{(5)}(0) & \calR^{(5)}(0) & \calR^{(5)}(0) & \calR^{(5)}(0) \\
7 & & \calR^{(5)}(0) & \calR^{(5)}(0) & \calR^{(5)}(0) & \calR^{(5)}(0) \\
8 & & & \calR^{(5)}(0) & \calR^{(5)}(0) & \calR^{(5)}(0) \\
9 & & & & \calR^{(5)}(0) & \calR^{(5)}(0) \\
10 & & & & & \calR^{(5)}(0)
\end{array}
\]
For $|\sigma_{[0,4)}(01)| = 11 < N \le 13 = |\sigma_{[0,5)}(01)|$, we have $m = 5$ and $\calT_N(n)$ is given by
\[
\begin{array}{c|c|c}
\hspace{-.4em}n\!\setminus\!N\hspace{-.4em} & 12 & 13 \\ \hline 
0 & \calR^{(5)} & \calR^{(6)} \\
1 & \calR^{(6)} & \calR^{(6)} \\
2 & \calR^{(5)}(0) {\cup} \calR^{(5)}(2) & \calR^{(6)} \\
3 & \calR^{(6)} & \calR^{(6)} \\
4 & \calR^{(5)}(0) {\cup} \calR^{(5)}(2) & \calR^{(6)} \\
5 & \calR^{(6)}(0) {\cup} \calR^{(5)}(1) & \calR^{(6)}(0) {\cup} \calR^{(6)}(1) \\
6 & \calR^{(5)}(0) & \calR^{(6)}(0) {\cup} \calR^{(6)}(1) \\
\end{array}
\quad
\begin{array}{c|c|c}
\hspace{-.4em}n\!\setminus\!N\hspace{-.4em} & 12 & 13 \\ \hline 
7 & \calR^{(6)}(0) {\cup} \calR^{(5)}(1) & \calR^{(6)}(0) {\cup} \calR^{(6)}(1) \\
8 & \calR^{(5)}(0) & \calR^{(6)}(0) {\cup} \calR^{(6)}(1) \\
9 & \calR^{(6)}(0) {\cup} \calR^{(5)}(1) & \calR^{(6)}(0) {\cup} \calR^{(6)}(1) \\
10 & \calR^{(5)}(0) & \calR^{(6)}(0) {\cup} \calR^{(6)}(1) \\
11 & \calR^{(6)}(1) & \calR^{(6)}(1) \\
12 & & \calR^{(6)}(1)  \\
\vphantom{13} & &
\end{array}
\]
Note that $N = 12$ is the case discussed in Remark~\ref{r:sharp}, where we have 6 different pieces.
\end{example}

\bigskip

\section{Acknowledgements}
We are strongly indebted to an anonymous referee who detected a mistake in a previous version of Theorem~1.2 (and Proposition~5.2).
We also thank Jean-Paul Allouche for his bibliographic~help.

This work was supported by the ERC grant DynAMiCs (101167561) of the European Research Council, by the bilateral grant SYMDYNAR (ANR-23-CE40-0024 and FWF~I~6750) of the Agence Nationale de la Recherche and the Austrian Science Fund, by the ANR project IZES (ANR-22-CE40-0011), and by the National Research Foundation of Korea (NRF) (RS-2023-00245719). This  was also  partially supported by the Simons Foundation grant (award no. SFI-MPS-T-Institutes-00010825) and from State Treasury funds as part of a task commissioned by the Minister of Science and Higher Education under the project ``Organization of the Simons Semesters at the Banach Center - New Energies in 2026-2028'' (agreement no. MNiSW/2025/DAP/491).

\begin{center}
\includegraphics[width=0.8\textwidth]{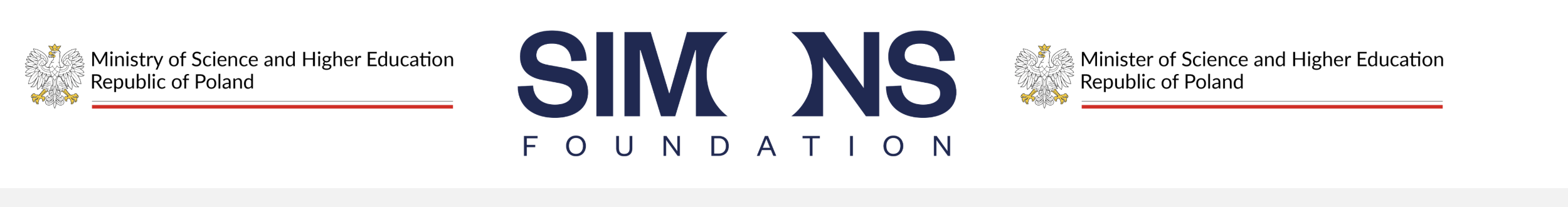}
\end{center}

\bibliographystyle{amsalpha}
\bibliography{3gap}
\end{document}